\documentclass[a4paper,reqno]{amsart}

\usepackage{amsmath,amssymb,amsthm,amsfonts}
\numberwithin{equation}{section}
\usepackage{libertine}
\usepackage{libertinust1math}
\usepackage[utf8]{inputenc} 
\usepackage{enumitem}
\usepackage{eucal}
\setlist{leftmargin=4ex}
\usepackage[numbers]{natbib}
\usepackage{tikz-cd}
\usepackage[hidelinks]{hyperref}
\usepackage{appendix}
\usepackage{mathtools}
\usepackage{zref-clever}
\zcsetup{cap=true}
\usepackage{quiver}
\usepackage{stmaryrd}
\usepackage{ebproof}
\usepackage{verbatim}
\DeclareSymbolFont{bbold}{U}{bbold}{m}{n}
\DeclareSymbolFontAlphabet{\mds}{bbold}
\tikzcdset{pullback/.style = {"\lrcorner"{anchor = center, pos = 0.125}, draw = none}}
\tikzcdset{pushout/.style = {"\lrcorner"{anchor=center, pos=0.125, rotate=180}, draw=none, from=2-2, to=1-1}}
\usetikzlibrary{nfold}

\newtheorem{theorem}{Theorem}[section]
\newtheorem*{theorem*}{Theorem}
\newtheorem{lemma}[theorem]{Lemma}
\newtheorem{corollary}[theorem]{Corollary}
\newtheorem{proposition}[theorem]{Proposition}

\theoremstyle{definition}
\newtheorem{example}[theorem]{Example}
\newtheorem{definition}[theorem]{Definition}

\newtheorem{remark}[theorem]{Remark}

\AddToHook{env/lemma/begin}{\zcsetup{countertype={theorem=lemma}}}
\AddToHook{env/corollary/begin}{\zcsetup{countertype={theorem=corollary}}}
\AddToHook{env/proposition/begin}{\zcsetup{countertype={theorem=proposition}}}
\AddToHook{env/construction/begin}{\zcsetup{countertype={theorem=construction}}}
\AddToHook{env/definition/begin}{\zcsetup{countertype={theorem=definition}}}
\AddToHook{env/example/begin}{\zcsetup{countertype={theorem=example}}}
\AddToHook{env/remark/begin}{\zcsetup{countertype={theorem=remark}}}
\AddToHook{env/notation/begin}{\zcsetup{countertype={theorem=notation}}}
\zcLanguageSetup{english}{
  type = construction,
    Name-sg = Construction,
    name-sg = construction,
    Name-pl = Constructions,
    name-pl = constructions,
}
\newcommand{\mc}[1]{\mathcal{#1}}
\newcommand{\mb}[1]{\mathbf{#1}}
\newcommand{\mbb}[1]{\mathbb{#1}}
\newcommand{\T}{\mbb T}
\newcommand{\Th}{\ms{Th}}
\newcommand{\LH}{\mbb{L}}
\newcommand{\rg}[1]{\operatorname{\mc O}_{#1}}

\newcommand{\mr}[1]{\mathrm{#1}}
\newcommand{\mf}[1]{\mathfrak{#1}}
\newcommand{\ms}[1]{\mathsf{#1}}
\newcommand{\Ind}{\mathrm{Ind}}

\newcommand{\Pro}{\mathbf{Pro}}

\newcommand{\Set}{\mb{Set}}

\newcommand{\End}{\operatorname{End}}

\newcommand{\sub}{\mr{Sub}}

\newcommand{\Kp}{\mb{Kp}}
\newcommand{\IKp}{\mb{IKp}}

\newcommand{\Kpp}{\Kp_{*}}
\newcommand{\Kpps}{\Kp_{*,\surj}}

\newcommand{\HA}{\mb{HA}}

\newcommand{\sh}{\mb{Sh}}

\newcommand{\Cont}{\mb{Cont}}

\newcommand{\op}{^{\mathrm{op}}}

\newcommand{\inv}{^{\mathrm{-1}}}

\newcommand{\qsi}[1]{\widetilde{#1}}

\newcommand{\ov}[1]{\overline{#1}}
\newcommand{\set}[1]{\{\,#1\,\}}
\newcommand{\eff}{\Leftrightarrow}
\newcommand{\qeff}{\quad\Leftrightarrow\quad}
\newcommand{\conjt}{\;\&\;}

\newcommand{\pair}[1]{\left\langle#1\right\rangle}

\newcommand{\nt}{\Rightarrow}
\newcommand{\scomp}[2]{\{\,#1\mid#2\,\}}
\newcommand{\yon}{\mathtt{y}}
\newcommand{\surj}{\twoheadrightarrow}
\newcommand{\inj}{\rightarrowtail}
\newcommand{\hook}{\hookrightarrow}

\newcommand{\prth}[1]{\left(#1\right)}
\newcommand{\fn}{_{\mr{f.}}}
\newcommand{\fni}{_{\mr{f.},\inj}}

\newcommand{\lfi}{_{\mr{l.f.},\inj}}

\newcommand{\dv}{\operatorname{\uparrow}}
\newcommand{\cv}{\operatorname{\downarrow}}

\newcommand{\dneg}{\neg\neg}
\newcommand{\disc}{_{\mr{disc}}}

\newcommand{\fa}[2]{\forall #1\!\in\! #2.\ }
\newcommand{\ex}[2]{\exists #1\!\in\! #2.\ }

\newcommand{\eq}{\leftrightarrow}
\newcommand{\tp}{\ms{tp}}
\newcommand{\Mod}{\mb{Mod}}
\newcommand{\Fil}{\mr{Fil}}
\newcommand{\Idl}{\mr{Idl}}

\newcommand{\spec}{\operatorname{\ms{Spec}}}

\DeclareFontFamily{U}{dmjhira}{}
\DeclareFontShape{U}{dmjhira}{m}{n}{ <-> dmjhira }{}
\DeclareRobustCommand{\yon}{\text{\usefont{U}{dmjhira}{m}{n}\symbol{"48}}}

\newcommand{\plo}{\!+\!1}

\newcommand{\cont}{^{\mr{cont}}}

\newcommand{\ct}{\varinjlim}
\newcommand{\lt}{\varprojlim}

\newcommand{\loc}{^{\mr{loc}}}
\newcommand{\lcf}{_{\mr{l.f.}}}
\renewcommand{\models}{\vDash}
\renewcommand{\ker}{\mf{k}}
\newcommand{\Trans}{\mb{Trans}}
\newcommand{\at}{_{\mr{at}}}

\title{Topological (semi-)Galois theory for local Heyting algebras}

\author{Lingyuan Ye}
\address{
Lingyuan \textsc{Ye} \newline
Department of Computer Science and Technology\newline
University of Cambridge\newline
Cambridge, UK\newline
\href{mailto:ye.lingyuan.ac@gmail.com}{\sf ye.lingyuan.ac@gmail.com}
}

\begin{document}
\begin{abstract}
  We show that the topos constructed by Ghilardi and Zawadowski, termed the K-topos in a previous work of us, can be equivalently described as the topos of continuous actions on a topological monoid $\mc M$; in fact, it can be chosen as the endomorphism monoid of the Fraïssé limit $\mc H$ of finite local Heyting algebras with the pointwise convergence topology. We establish many topological, order theoretic, and algebraic properties of the Fraïssé limit $\mc H$ and its endomorphism monoid $\mc M$. We show that uniform interpolation for intuitionistic proposition logic is equivalent to the existence of model completion $\LH^*$ for the theory of local Heyting algebras. In fact, the atomic topos $\Cont(\mc G)$ for the topological group of automorphisms of $\mc H$ is the Booleanisation of the classifying topos of $\LH^*$, and it classifies locally finite existentially closed local Heyting algebras. From the atomic site presentation of $\Cont(\mc G)$, we show that a locally finite local Heyting algebra is existentially closed if and only if it satisfies the density and (a slight modification of) splitting axioms introduced by Darniere and Junker, and how these two axioms corresponds to $\alpha$- and $\beta$-reductions of Kripke frames introduced by Bezhanishvili.
\end{abstract}
\maketitle              
\setcounter{tocdepth}{1}
\tableofcontents

\section{Introduction}

This starting point of this paper is a pure topos-theoretic observation: the sheaf topos constructed by~\citet{Ghilardi2002}, which was used to prove uniform interpolation for intuitionistic proposition logic (IPC) and the existence of model completion for the theory of Heyting algebras, can be equivalently described as a \emph{topos of continuous actions for a topological monoid}.

\subsection{K-topos is of topological semi-Galois type}

In our previous work~\citet{YE_2026}, this topos was termed the \emph{K-topos} and denoted as $\mc K$, since it is defined as the topos of sheaves on the category of finite Kripke frames with the canonical topology (cf.~\zcref{subsec:K-as-classifying}). Intuitively, a sheaf in $\mc K$ specifies a set of \emph{models}, or \emph{evaluations}, over each finite Kripke frame. Since IPC has the finite model property, the category of finitely presented Heyting algebras thus can be faithfully embeds into the K-topos via this sheaf of models construction. In fact, \emph{ibid}.\ has shown that the dual category of profinite Heyting algebras can be seen as a full subcategory of $\mc K$, and in fact the latter is the \emph{ex/reg-completion} of the former.

In~\citet{YE_2026} we have already established quite some topos-theoretic properties of the K-topos, including it is supercompactly generated, two-valued, and has a (pre-)cohesive structure. These are typical behaviours for a topos of the form $\Cont(M)$ of continuous actions for a topological monoid $M$ (cf.~\citet{rogersthesis}). And our first main result, using the characterisations given in \emph{ibid.} is that $\mc K$ is indeed of this form:\footnote{This observation was first made in a discussion with \emph{Rodrigo Nicolau Almeida}, inspired by a result communicated to us in this meeting.}

\begin{theorem*}[\ref{thm:K-topos-is-monoidal}]
  The K-topos is equivalent to the topos $\Cont(\mc M)$ of continuous actions of the topological monoid $\mc M \coloneq \End(\mc H)$ of endomorphisms of the Fraïssé limit $\mc H$ of finite local Heyting algebras, with pointwise convergence topology. 
\end{theorem*}

As a consequence, $\mc K$ can also be seen as the classifying topos of the geometric theory of the Fraïssé limit $\mc H$, in the geometric language of Heyting algebras (\zcref{cor:K-is-the-geometric-theory-of-H}). In~\zcref{sec:K-topos-monoid} we will also provide more detailed information of how the above equivalence is realised (\zcref{prop:stalk-at-H}), and characterise the dual subcategory of profinite Heyting algebras in terms of their associated $\mc M$-actions (\zcref{prop:characterise-IKp}). 

In fact, the continuous $\mc M$-set associated to a profinite Heyting algebra is simply the set of continuous homomorphisms into the discrete algebra $\mc H$, with the canonical $\mc M$-action (\zcref{prop:image-finite-as-M-set}). Thus in the future, it is perhaps instructive to study the associated \emph{semi-Galois theory} of profinite Heyting algebras, as they can be equivalently identified as continuous $\mc M$-sets by mapping into $\mc H$.

\subsection{The Fraïssé limit and its endomorphism monoid}

It is then natural to study the properties of the Fraïssé limit $\mc H$ of finite local Heyting algebras and its endomorphism monoid $\mc M$, which we do in~\zcref{sec:H,sec:M}, respectively. We will see that the Esakia space $\spec\mc H$ has a \emph{tree order} (\zcref{thm:spec-H-tree-order}), which implies $\mc H$ is \emph{completely normal} in the sense of~\citet{wehrung2019spectral} (\zcref{cor:completely-normal}). In fact, the tree order on $\spec\mc H$ is quite special, where its points can be distinguished by their maximal extensions (\zcref{thm:prime-determined-by-maximal}). This is a consequence of $\mc H$ being \emph{completely regular}, i.e.\ it is generated by its $\dneg$-closed elements as a \emph{distributive lattice} (\zcref{rem:complete-regular}). In fact, its closed subspace $(\spec\mc H)_{\max}$ of maximal points is homeomorphic to the Cantor space (\zcref{prop:max-cantor}).

The topological endomorphism monoid $\mc M$ is zero-dimensional, though none-compact (\zcref{prop:not-compact}). However, it turns out that it has a compact quotient space, which is $\spec\mc H$: by mapping each endomorphism to its kernel in $\mc H$, we get an open surjection which we call the kernel quotient $\ker \colon \mc M \to \spec\mc H$ (\zcref{thm:kernel-quotient}). This is the key observation to obtain the following Galois-type result:

\begin{theorem*}[\ref{thm:closed-ideal-filter}, \ref{cor:clopen-left-ideal}]
  The inverse image of $\ker \colon \mc M \surj \spec\mc H$ induces a dual isomorphism between closed upsets of $\spec\mc H$, or filters on $\mc H$, and closed left ideals of $\mc M$,
  \[ \ker\inv \colon \Fil(\mc H)\op \cong \Idl^c_l(\mc M). \]
  Under this isomorphism, $\mc H$ as principle filters are isomorphic to clopen left ideals of $\mc M$,
  \[ \ker\inv \colon \mc H \cong \Idl^{cp}_l(\mc M). \]
\end{theorem*}

\subsection{Model-completion and uniform interpolation}

\zcref{sec:model-completion} makes a slight detour to study the model completion of the classical first-order theory $\LH$ of local Heyting algebras and uniform interpolation of IPC. It is shown in~\citet{Ghilardi2002} that IPC having uniform interpolation implies the classical first-order theory of Heyting algebras having a model completion. We show the same also holds for $\LH$ of local Heyting algebras (\zcref{thm:LH-has-model-completion}). In fact, our development shows that $\LH$ is the more natural base theory to study uniform interpolation, due to the following observation:

\begin{theorem*}[\ref{thm:type-space-are-esakia}]
  For any $n\in\omega$, the type space $S_n(\LH^*)$ is isomorphic to $\spec H[n]$, where $H[n]$ is the free Heyting algebra on $n$ generators.
\end{theorem*}

As a consequence, we recover the result by~\citet{VGOOL201869} that the canonical projection maps between Esakia spaces of finitely generated free Heyting algebras are \emph{open} (\zcref{cor:open-esakia-map}), since the canonical maps between type spaces are always open.

\subsection{The topological Galois theory of local Heyting algebras}

The model completion $\LH^*$ is in fact closely related to a Galois theory of local Heyting algebras, which we study in~\zcref{sec:G}. Let $\mc G$ be the topological automorphism group of $\mc H$, i.e.\ $\mc G \subseteq \mc M$ is the closed subgroup of units. Like the case of $\mc K$, $\Cont(\mc G)$ also admits a site presentation from finite rooted Kripke frames (\zcref{thm:site-for-cont-G}), and this results in a topological Galois theory of extensions of finite local Heyting algebras: for any subalgebra $A\subseteq\mc H$, let $N_A\subseteq\mc G$ denote the open subgroup of $\mc G$ fixing elements in $A$:

\begin{theorem*}[\ref{thm:galois-for-finite-local-Heyting-algebra}]
  Let $A \subseteq \mc H$ be a finite subalgebra. Then there is a dual isomorphism below,
  \[ \set{\text{finite local extensions of $A$ in $\mc H$}}\op \cong \set{\text{concrete open subgroups contained in $N_A$}}, \]
  where an open subgroup corresponds to the finite local Heyting algebra of its fixed-points.
\end{theorem*}

In the correspondence above, unfortunately not every open subgroup classifies an extension of finite local Heyting algebras (\zcref{lem:not-exact}), for a reason similar to the fact that the dual category of profinite Heyting algebras is not exact (cf.~\citet{YE_2026}). The notion of concrete open subgroup is introduced to remedy this fact (\zcref{def:concrete}), and we will see that these subgroups are completely determined by two conjugacy classes of open subgroups determined by the orbits of $\dneg$-dense and $\dneg$-closed elements in $\mc H$ (\zcref{prop:concrete-orbit}).

\subsection{The topological Galois topos as a classifying topos}

From a logical perspective, we show the connected atomic topos $\Cont(\mc G)$ of continuous $\mc G$-actions is the \emph{Booleanisation} of the classifying topos $\Set[\LH^*]$ of the model completion of local Heyting algebras (\zcref{cor:contG-is-double-negation}); we infer this from a general characterisation of when the Booleanisation of the classifying topos of a classical first-order logic is atomic (\zcref{prop:booleanisation-atomic,prop:double-negation-topological-group}).

The three topoi $\Cont(\mc M),\Cont(\mc G)$ and $\Set[\LH^*]$ are all related by being the classifying topoi of the theories of $\mc H$ in different languages: $\Cont(\mc M)$ classifies the theory of $\mc H$ in the geometric language of Heyting algebras (\zcref{cor:K-is-the-geometric-theory-of-H}); $\Set[\LH^*]$ classifies the classical first-order theory of $\mc H$ (\zcref{cor:H-is-the-prime-existentially-closed-model}); and $\Cont(\mc G)$ classifies the geometric theory of $\mc H$ in the classical first-order language of Heyting algebras (\zcref{cor:contG-is-double-negation}). In fact, the topological, logical, and Galois-theoretic aspects are closely tied together by the below pullback diagram of topoi:

\begin{theorem*}[\ref{thm:double-negation-atomic}]
  We have a pullback diagram of topoi, where here $\LH_c$ denotes the \emph{coherent} theory of local Heyting algebras,
  \[\begin{tikzcd}
    {\Cont(\mc G) \simeq \Set[\LH^*]_{\dneg}} & {\Set[\LH^*]} \\
    {\Cont(\mc M) \simeq \mc K} & {\Set[\LH_c]}
    \arrow[hook, from=1-1, to=1-2]
    \arrow[two heads, from=1-1, to=2-1]
    \arrow["\lrcorner"{anchor=center, pos=0.125}, draw=none, from=1-1, to=2-2]
    \arrow[two heads, from=1-2, to=2-2]
    \arrow[hook, from=2-1, to=2-2]
  \end{tikzcd}\]
  In particular, the category of points of $\Cont(\mc G)$ is the category of locally finite existentially closed local Heyting algebras with embeddings between them.
\end{theorem*}

\subsection{Density, splitting, and locally finite existentially closed local Heyting algebras}

The final \zcref{sec:closed} provides a characterisation of locally finite existentially closed local Heyting algebras, via the atomic site presentation of $\Cont(\mc G)$. In particular, we show that the two axioms of density and splitting introduced in~\citet{darniere_model-completion_2010} arise naturally from two generating classes of covering maps for the atomic site of $\Cont(\mc G)$, denoted as \emph{$\alpha$- and $\beta$-reductions} by~\citet{bezhanishvili2006lattices}. Being a point for the topology generated by $\alpha$-reductions corresponds to a locally finite local Heyting algebra that satisfies the density axiom (\zcref{prop:density}); similarly being a point for the topology generated by $\beta$-reductions corresponds to one satisfying the (local) splitting axiom (\zcref{prop:splitting}). As a consequence, we obtain a topos theoretic proof that a locally finite local Heyting algebra is existentially closed if and only if it satisfies density and (local) splitting (\zcref{thm:alpha-beta-thm}).

\subsection{Notation and preliminaries}

One of the most important advantages for topos theory is that it allows for drawing connections in widely different fields, as we hope to exhibit through the current work as an example. Hence, this paper utilises many different techniques from topos theory, intuitionistic propositional logic, model theory, Fraïssé theory, the theory of monoids, topological Galois theory etc. To prepare the reader with basic knowledge and to provide references for each topic, we have a quite extensive \zcref{sec:preliminary} of preliminaries. We also take this opportunity to fix notations. The reader could skip reading this section and refer to them later when needed.

\subsection*{AI disclosure}

AI was used during this work mainly to locate references. A few results were obtained during these discussions, though the direction and results of this work reflect purely the author's own intellectual pursuits and (limit of) knowledge. None of the texts were written by AI, and we take full responsibility of the content.

\section{Preliminaries}\label{sec:preliminary}

\subsection{Heyting algebras}\label{subsec:Heyting}

For any Heyting algebra $H$ and Heyting term $t(\ov x)$, we write the induced evaluation map as 
\[ t_H \colon H^n \to H. \]
If $H$ is clear from the context, we might simply write the evaluation map as $t$.

Given a Heyting algebra morphism $f \colon H \to E$, its \emph{kernel} is the following filter on $H$,
\[ \ker f \coloneq f\inv(1). \]
In this case, $f$ can be factored as a quotient by the kernel followed by an embedding,
\[
\begin{tikzcd}
  H \ar[rr, "f"] \ar[dr, two heads] && E \\
  & H/\ker f \ar[ur, dashed, tail]
\end{tikzcd}
\]
In particular, $f$ itself is an embedding if and only if $\ker f = \set{1}$.

We say a Heyting algebra is \emph{local}, if it is non-trivial, and for any $x,y$ if $x \vee y = 1$ then $x = 1$ or $y = 1$. The kernel of any map $f \colon H \to E$ with $E$ local is always a prime filter. On the other hand, given any prime filter $\mf p$, the \emph{localisation} at $\mf p$ of $H$ is the quotient under this prime filter,
\[ H_{\mf p} \coloneq H/\mf p, \]
which is always a local Heyting algebra.

For any Heyting algebra $H$, we use $\qsi H$ to denote its \emph{Sierpi\'nski cone} along the global section map $\ms t \colon H \to 2$, where $\ms t(a) = 1$ if and only if $a = 1$. Explicitly, $\qsi H = H \cup \set{\star}$, where
\[ a < \star < 1, \quad \fa{a \neq 1}{H} \]
In this case, a morphism $f \colon \qsi H \to E$ is injective if and only if $f(\star) < 1$. The natural inclusion $H \inj \qsi H$ embeds any Heyting algebra into a local one; in fact, $H$ is naturally a \emph{retract} of $\qsi H$, by sending $\star$ to $1$. 

\subsection{Priestley and Esakia duality}\label{subsec:duality}

Here we briefly review the Priestley and Esakia duality of distributive lattices and Heyting algebras; for more detailed information we refer the reader to~\citet{Gehrke_van}. For any distributive lattice $D$, we denote its Priestley dual space as $\spec D$, which is a Stone space equipped with a closed partial order that is separated in the following sense: if $x \not\le y$ then there exists a clopen upset $U$ that $x\in U$ while $y\not\in U$. The points in $\spec D$ can be identified as \emph{prime filters} in $D$, where the order is the natural inclusion order on them. The topology on $\spec D$ are generated by clopen subsets determined by elements in $D$: for any $a\in D$, we have a clopen subset
\[ \rg a \coloneq \scomp{\mf p\in\spec D}{a \in \mf p}. \]
In fact, elements in $D$ can be identified as clopen upsets in $\spec D$, ordered with the natural inclusion order. This way, filters on $D$ are naturally identified as closed upsets.

For a Heyting algebra $H$, $\spec H$ is also known as its Esakia space. A morphism between Esakia spaces are continuous \emph{p-morphisms} between them; a map between posets is a p-morphism if and only if it is open in the Alexandroff topology. 

When restricted to the category $\HA\fn$ of finite Heyting algebras, we obtain a duality 
\[ \mc U \colon \Kp\op \simeq \HA\fn : \spec, \]
where $\Kp$ is the category of finite posets with p-morphisms, and $\mc U$ simply takes a poset to its upward closed subsets. To distinguish with the category of finite posets, we will refer to objects in $\Kp$ as finite Kripke frames, as indicating that we are taking p-morphisms between them as morphisms.

The category $\Kp$ also contains a full subcategory $\Kpp$ of \emph{rooted} finite Kripke frames, viz.\ those with a bottom element. Under the above finite Esakia duality $\Kp\op \simeq \HA\fn$, the subcategory $\Kpp$ corresponds to \emph{local} finite Heyting algebras,
\[ \mc U \colon \Kpp\op \simeq \HA\fn\loc : \spec. \]

The ind-completion of $\HA\fn$ is the category $\HA\lcf$ of \emph{locally finite} Heyting algebras,
\[ \Ind(\HA\fn) \simeq \HA\lcf. \]
Equivalently, a Heyting algebra is locally finite if and only if every finite subset generates a finite sub Heyting algebra. From this description, it is easy to see that locally finite Heyting algebras are closed under subalgebras, quotients, and finite products in the class of Heyting algebras. For finite local Heyting algebras, similarly we have
\[ \Ind(\HA\loc\fn) \simeq \HA\loc\lcf. \]

\subsection{Uniform interpolation}\label{subsec:uniform-interpolation}

It is first shown by~\citet{pitts_interpretation_1992} that IPC has \emph{uniform interpolation}. This means for any Heyting algebra term $t(x,\ov y)$, there are two terms $\ms E_xt(\ov y)$ and $\ms A_xt(\ov y)$ with free variables contained in $\ov y$, satisfying the following conditions: let $\mbb H$ denote the algebraic theory of Heyting algebras,
\begin{align*}
  \mbb H \vdash s(\ov y) \to t(x,\ov y) = 1 &\qeff \mbb H \vdash s(\ov y) \to \ms A_xt(\ov y) = 1, \\
  \mbb H \vdash t(x,\ov y) \to s(\ov y) = 1 &\qeff \mbb H \vdash \ms E_xt(\ov y) \to s(\ov y) = 1,
\end{align*}
for any Heyting term $s(\ov y)$. More generally, for any Heyting algebra $H$, let $H[x]$ denote the free Heyting algebra generated over $H$ by one generator; then the canonical inclusion $H \inj H[x]$ has both a left and right adjoint,
\[\begin{tikzcd}
	H & {H[x]}
	\arrow[""{name=0, anchor=center, inner sep=0}, tail, from=1-1, to=1-2]
	\arrow[""{name=1, anchor=center, inner sep=0}, "{\ms A_x}", curve={height=-18pt}, from=1-2, to=1-1]
	\arrow[""{name=2, anchor=center, inner sep=0}, "{\ms E_x}"', curve={height=18pt}, from=1-2, to=1-1]
	\arrow["\dashv"{anchor=center, rotate=-90}, draw=none, from=0, to=1]
	\arrow["\dashv"{anchor=center, rotate=-90}, draw=none, from=2, to=0]
\end{tikzcd}\]

\subsection{Fraïssé limit}\label{subsec:fraisse}

We refer the reader to~\citet[Sec.~7.1]{Hodges_1993} for a classical presentation of the Fraïssé construction. Here we adopt a more category-theory friendly formulation, which corresponds essentially to the classical construction and can be seen as special cases of the more general categorical developments by~\citet{Kubiś2015,caramello_fraisses_2014}. 

Let $\mc C$ be a category of finite structures for some finite signature of first-order logic, with homomorphisms between them. Suppose $\mc C$ satisfies the following properties:
\begin{itemize}
  \item \emph{hereditary}: for any $A\in\mc C$, any substructure of $A$ also belongs to $\mc C$;
  \item \emph{amalgamation}: for any embeddings indicated as solid arrows below, it can be completed as a commutative square of embeddings,
  \[
  \begin{tikzcd}
    A \ar[r, tail] \ar[d, tail] & B \ar[d, tail, dashed] \\
    C \ar[r, tail, dashed] & D
  \end{tikzcd}
  \]
  \item \emph{joint embedding property}: for any $A,B\in\mc C$, there exists $C\in\mc C$ such that $A,B$ both embeds into $C$,
  \[
  \begin{tikzcd}
    A \ar[r, dashed, tail] & C & B \ar[l, tail, dashed]
  \end{tikzcd}
  \]
\end{itemize}
In this case, there is a \emph{Fraïssé sequence} in $\mc C$, which is a chain of embeddings $A_0 \subseteq A_1 \subseteq \cdots$ satisfying the following properties:
\begin{itemize}
  \item for any $A\in\mc C$, there exists some $n$ such that $A$ embeds into $A_n$;
  \item for any $A_n \subseteq B$, there exists $m$ such that
  \[ 
  \begin{tikzcd}
    A_n \ar[rr, tail] \ar[dr, tail] & & A_m \\
    & B \ar[ur, dashed, tail]
  \end{tikzcd}
  \]
\end{itemize}
The sequential colimit $\mc A$ of this chain is the \emph{Fraïssé limit} of $\mc C$, which is determined up to isomorphism by the following properties:
\begin{itemize}
  \item \emph{universal}: finite substructures of $\mc A$ are, up to isomorphism, exactly those in $\mc C$;
  \item \emph{homogeneous}: for any embedding $A \subseteq \mc A$ for any $A\in\mc C$ and any extension $A \subseteq B$ in $\mc C$, $B$ also embeds into $\mc A$ over $A$,
  \[
  \begin{tikzcd}
    A \ar[dr, tail] \ar[rr, tail] & & \mc H \\
    & B \ar[ur, dashed, tail]
  \end{tikzcd}
  \]
  \item \emph{ultrahomogeneous}: every isomorphism between finite substructures of $\mc A$ can be extended into an automorphism of $\mc A$.
\end{itemize}

\begin{remark}[Embedding of countable filtered colimits]\label{rem:extended-universality}
  The Fraïssé limit $\mc A$ being universal and homogeneous furthermore implies that any countable filtered colimit of embeddings in $\mc C$ also embeds into $\mc A$.
\end{remark}

\begin{remark}[Homomorphism-homogeneous Fraïssé limits]\label{rem:homo-homo}
  If $\mc C$ furthermore satisfies the \emph{homomorphism amalgamation property}, i.e.\ in the definition square of amalgamation above, one do not require $A \to B$ or $C \to D$ to be embeddings, then by~\citet[Prop.~3.8 \& Rem.~3.1]{dolinka_bergman_2014}, the Fraïssé limit $\mc A$ is also \emph{homomorphism-homogeneous}: for any embedding $A,B \subseteq \mc A$ for $A,B\in\mc C$, any homomorphism $A \to B$ can be extended into an endomorphism on $\mc A$.
\end{remark}

\begin{example}[The Fraïssé limit of finite local Heyting algebras]\label{exm:H}
  Consider the category $\HA\fn\loc$ of \emph{finite local Heyting algebras}. Notice that locality itself is not an equational axiom, but it is still universal. Hence, local Heyting algebras are closed under subalgebras. It is also well-known that it has amalgamation and joint embedding property, and also homomorphism amalgamation property; for a proof via duality, see~\zcref{thm:K-topos-is-monoidal}. Hence, $\HA\fn\loc$ has a Fraïssé limit, which throughout this paper will be denoted as $\mc H$, that is universal, homogeneous, ultrahomogeneous, and homomorphism-homogeneous.
\end{example}

\subsection{Some model theory}\label{subsec:model-theory}

We will need some model theory notions and background, and we refer the reader to the textbook~\citet{Hodges_1993}. We first record some syntactic notions we are going to use throughout this paper. A \emph{context} $\ov x$ is a list of variables of finite length; a term or formula in context $\ov x$ are often denoted as $t(\ov x)$ or $\varphi(\ov x)$, where the free variables of $t$ or $\varphi$ are contained in $\ov x$; a \emph{sentence} is a formula in the empty context. We also record the following classes of formulas:
\begin{itemize}
  \item a \emph{cartesian} formula is a finite conjunction of atomic formulas;\footnote{The name comes from the fact that these are exactly the generating objects for the cartesian syntactic category of an algebraic theory.} 
  \item a \emph{literal} is an atomic formula or negated atomic formula; 
  \item a \emph{semi-cartesian} formula is a finite conjunction of literals; 
  \item a \emph{primitive} formula is of the form $\exists x.\,\varphi(x,\ov y)$, where $\varphi(x,\ov y)$ is semi-cartesian;
  \item a \emph{coherent} formula is one whose connectives only use $(\top,\wedge,\bot,\vee,\exists,=)$; a formula is \emph{geometric} if it is coherent besides with possibly infinite disjunctions.
\end{itemize}

\begin{remark}[Coherent vs.\ classical first-order theories]
  In categorical logic, a \emph{coherent} or \emph{geometric} theory is one axiomatised by sequents of coherent or geometric formulas (cf.~\citet[D1.3]{johnstone2002sketches}). However, the difference with classical first-order theories lies more in the lack of \emph{negation} and \emph{universal quantifier} in the syntax. The result is that the morphisms in the category $\Mod(\T)$ of models of a coherent or geometric theory $\T$ is naturally \emph{homomorphisms} between them, since they are the ones preserving the satisfaction relation of coherent or geometric formulas.
  
  In this paper, by a \emph{first-order theory} we always mean a theory in \emph{classical} first-order logic, and we will explicitly say so when referring to a geometric or coherent theory. However, first-order theories can also be viewed as coherent theories through the process of \emph{Morleyisation} (cf.~\citet[D1.5.13]{johnstone2002sketches}). Explicitly, if we add to a coherent theory $\T$ the negation of equality, then its category of models will have the same objects but now with \emph{embeddings} between them; similarly, if we add all negations, then the morphisms now become \emph{elementary embeddings}.
\end{remark}

We will mainly work with single sorted first-order theories within countable signatures, unless otherwise stated. The \emph{type spaces} of such a theory $\T$ is a sequence of Stone spaces $\set{S_n(\T)}_{n\in\omega}$, where $S_n(\T)$ is the dual space of the Boolean algebra of $\T$-formulas within the context $\ov x = (x_1,\cdots,x_n)$ up to $\T$-provable equivalence. Given a model $X$ of $\T$, and any finite tuple $\ov a\in M^n$, it realises the following type in $S_n(\T)$,
\[ \tp(\ov a) \coloneq \scomp{\varphi(\ov x)}{X \models \varphi(\ov a)}, \]
where by construction the right hand side is an ultrafilter on $\T$-formulas within context $\ov x$, and hence corresponds to a point in $S_n(\T)$.

A type in $S_n(\T)$ is \emph{isolated} if it is an isolated point in the Stone topology; equivalently it corresponds to the principle filter of some complete formula $\varphi(\ov x)$; $\varphi(\ov x)$ is complete if it can decide every formula within context $\ov x$: $\T$ proves $\varphi(\ov x) \to \psi(\ov x)$ or $\varphi(\ov x) \to \neg\psi(\ov x)$, for any $\psi(\ov x)$. 

Any model $M$ determines a complete theory $\Th(M)$ of itself, viz.\ the set of sentences that are true in $M$. A model $M$ of $\T$ is \emph{atomic} if it only realises isolated types in the complete theory $\Th(M)$, i.e.\ for any $\ov a\in M^n$, the type $\tp(\ov a)$ is isolated in $S_n(\Th(M))$.

A model $M$ of $\T$ is \emph{prime} if it elementarily embeds into any $\T$-model. Equivalently, it is a weakly initial object in the category $\Mod(\T)$ of models of $\T$. By the omitting type theorem, a prime model is always atomic. On the other hand, by a back-and-forth argument one can also show that a countable atomic model is prime.

A model $M$ of $\T$ is \emph{existentially closed}, if for any embedding $M \subseteq N$ of $\T$-models and any finite tuple $\ov a\in M^n$, if a primitive formula $\exists x.\,\varphi(x,\ov y)$ is satisfied at $N$ with $\ov a$, then it is also satisfied at $M$,
\[ N \models \exists x.\,\varphi(x,\ov a) \nt M \models \exists x.\,\varphi(x,\ov a). \]
In particular, if $\T$ admits \emph{quantifier elimination}, i.e.\ every first-order formula, or equivalently every primitive formula, is equivalent to a quantifier free one, then every model of $\T$ is existentially closed. 

The primary examples of first-order theories we are going to consider in this paper are indeed \emph{universal}, viz.\ axiomatised by statements of the form $\forall \ov x.\,\varphi(\ov x)$, where $\varphi(\ov x)$ is quantifier free. In this case, $\T$ has a \emph{model companion} $\T^*$ if the class of existentially closed $\T$-models is itself elementarily, and $\T^*$ is the first-order theory of existentially closed $\T$-models (cf.~\citet[Thm.~8.3.6]{Hodges_1993}). In this case, $\T^*$ is the \emph{model completion} of $\T$ if the following equivalent conditions hold (cf.~\citet[Exer.~8.4.8-8.4.9]{Hodges_1993}):
\begin{itemize}
  \item embeddings of $\T$-models have the amalgamation property (cf.~\zcref{subsec:fraisse});
  \item $\T^*$ has quantifier elimination.
\end{itemize}

\subsection{Monoids and their ideals}\label{subsec:monoid}

For a reference on the basic theory of monoids and semigroups we refer the reader to~\citet{Steinberg2016}. For any monoid $M$, a left (resp.\ right) ideal is a subset $I$ closed under left (resp.\ right) $M$ actions, viz.\ $MI \subseteq I$ (resp.\ $IM \subseteq M$). We say an ideal $I$ is two-sided if it is both a left and right ideal.

Without further specification, by an $M$-set we always mean a \emph{left} $M$-set, which is a set $X$ equipped with an action of $M$ on the left that is associative and unital. Similarly one have the notion of a right $M$-set. For instance, any left (resp.\ right) ideal $I$ is naturally a left (resp.\ right) $M$-set. 

We will sometimes utilise Green's relations introduced in~\citet{green1951structure}; also see~\citet[Sec.~I.1.5]{Steinberg2016}. Given $x,y\in M$, we define 
\begin{itemize}
  \item $x \sim_L y$ if $Mx = My$;
  \item $x \sim_R y$ if $xM = yM$;
  \item $x \sim_J y$ if $MxM = MyM$;
\end{itemize}
In other words, $x,y$ have the relation $\sim_L$ (resp.\ $\sim_R$, $\sim_J$) if they generate the same left (resp.\ right, two-sided) ideal. In fact, we will also need a relative version of this introduced by~\citet{wallace1963relative}, where in the definition above $M$ is replaced by an arbitrary two-sided ideal $I$, and we denote the resulting equivalence relations as $\sim^I_L$, $\sim^I_R$ and $\sim^I_J$, respectively. The relation $\sim^I_L$ (resp.\ $\sim^I_R$) will be a \emph{right (resp.\ left) congruence} on $M$, so that the quotient $M/\sim^I_L$ is naturally a right (resp.\ left) $M$-set. 

\subsection{Topoi of continuous monoid actions}

The primary reference for this topic we use is~\citet{rogersthesis}.\footnote{Notice that by default an $M$-set in~\citet{rogersthesis} is a \emph{right} $M$-set; to avoid mentioning the opposite of an endomorphism monoid we have reversed the convention. \emph{Caveat lector}!} Let $M$ be a topological monoid. Given an $M$-set $X$ and $x\in X$, we say $x$ is \emph{continuous} if for any $f\in M$, the following subset is clopen in $\mc M$,
\[ \mc I^f_x \coloneq \scomp{g\in M}{f \cdot x = g \cdot x}. \]
When all elements in $X$ are continuous, we say $X$ is a continuous $M$-set, and the category of continuous $M$-sets is denoted by $\Cont(M)$. This is indeed a Grothendieck topos.

The category of all $M$-sets can thus be identified as $\Cont(M\disc)$, where $M\disc$ is the monoid $M$ with the discrete topology. There is a hyperconnected geometric morphism 
\[ \Cont(M\disc) \surj \Cont(M), \]
whose inverse image is the canonical fully faithful inclusion and the direct image takes an $M$-set $X$ to its subset of continuous elements.

\section{The topological monoid representation of the K-topos}\label{sec:K-topos-monoid}

The goal of this section is to show that $\mc K$ is equivalently the topos of continuous actions for a topological monoid.

\subsection{A brief review of the K-topos}\label{subsec:K-as-classifying}

Let us first review the site presentations for $\mc K$ already constructed in~\citet{Ghilardi2002}; we will be following the notation of~\citet{YE_2026}. The category $\Kp$ of finite Kripke frames has a canonical topology $J$, which are generated by finite jointly surjective families of maps. By definition, $\mc K$ is the sheaf topos on this site. The site $(\Kp,J)$ also restricts to a subsite $(\Kpp,J)$, where now $J$ is generated by single surjective maps. This is a \emph{dense} subsite, and thus we have 
\[ \mc K \simeq \sh(\Kp,J) \simeq \sh(\Kpp,J). \]

There is a semi-cartesian monoidal product on $\Kp$, which also restricts to $\Kpp$. Given $P,Q \in \Kp$, we write $P \otimes Q$ for the finite Kripke frame whose underlying poset is the cartesian product of $P$ and $Q$; however, this is \emph{not} the cartesian product in $\Kp$. In fact, such a monoidal tensor exists in all the slices, where the tensor $P \otimes_R Q$ in $\Kp/R$ is given by pullbacks of the underlying posets; we called them \emph{monoidal pullbacks} in~\citet{YE_2026}. These monoidal tensors and pullbacks can be used to show that jointly surjective families are stable under pullback of sieves, thus showing $J$ is a well-defined topology on $\Kp$.

We also recall from~\citet[Sec.~7.3]{Ghilardi2002} that $\mc K$ classifies a quotient theory $\mbb K$ of the geometric theory of Heyting algebras; an explicit geometric axiomatisation of $\mbb K$ can be given in addition to Heyting algebra equations as follows:
\begin{itemize}
  \item The axioms of \emph{local} Heyting algebras,
  \begin{equation}\label{eq:axiom-locality}
    0 = 1 \vdash \bot, \quad x \vee y = 1 \vdash x = 1 \vee y = 1
  \end{equation}
  \item For any context $\ov x$ of length $n$, let $\Phi_n$ be the set of conjunctions of equations $\varphi(\ov x)$ where $H[n]/\varphi$ is finite, with $H[n]$ the free Heyting algebra on $n$ generators; then we have the family of axiom for each $n\in\omega$,
  \begin{equation}\label{eq:axiom-locally-finite}
    \top \vdash \bigvee_{\varphi(\ov x)\in\Phi_n}\varphi(\ov x)
  \end{equation}
  \item For any conjunctions of equations $\varphi(\ov x)$ and $\psi(\ov x,\ov y)$, if $H[n]/\varphi \to H[n+m]/\psi$ is an embedding, we have an axiom
  \begin{equation}\label{eq:axiom-algebraically-closed}
    \varphi(\ov x) \vdash \exists\ov y.\, \psi(\ov x,\ov y).
  \end{equation}
\end{itemize}

As mentioned in Sec.~7.5 of \emph{loc.\ cit.}, the points of $\mc K$ corresponds to \emph{local, locally finite, and algebraically closed} Heyting algebras. Here, a Heyting algebra $H$ being algebraically closed means that whenever a cartesian formula with parameters from $H$ having a solution in an extension of $H$, it also has a solution in $H$. Hence, this notion is slightly weaker than being existentially closed, where we require this not only for cartesian formulas but also for semi-cartesian formulas (cf.~\zcref{subsec:model-theory}). For a locally finite Heyting algebra $H$, being algebraically closed is equivalent to being \emph{right injective} with respect to embeddings of finite Heyting algebras; we will provide more detailed information in~\zcref{subsec:fraisse-limit}. 

\subsection{K-topos as a topos of continuous monoid actions}

In~\citet{YE_2026} we have shown that $\mc K$ enjoys many properties as a topos of continuous actions of a monoid, e.g.\ it is \emph{supercompactly generated} and \emph{two-valued}. This utilises the site presentation $(\Kpp,J)$ for $\mc K$, and as mentioned in \emph{ibid}., $(\Kpp,J)$ is a \emph{principal site} in the sense of~\citet[Sec.~6.2.2]{rogersthesis}. By the characterisation in~\citet{rogersthesis}, we can in fact directly show the following result:

\begin{theorem}\label{thm:K-topos-is-monoidal}
  The K-topos is equivalent to the topos $\Cont(\mc M)$ of continuous actions of the topological monoid $\mc M \coloneq \End(\mc H)$ of endomorphisms of the Fraïssé limit $\mc H$ of finite local Heyting algebras, with pointwise convergence topology. 
\end{theorem}
\begin{proof}
  By~\citet[Thm.~6.3.1]{rogersthesis}, to show $\mc K \simeq \sh(\Kpp,J)$ is a topos of continuous monoid actions, it suffices to show the following: 
  \begin{enumerate}
    \item The generating coverings in $\Kpp$, viz.\ surjections, are the left class of an orthogonal factorisation system, where maps in the right class are monos.
    \item $\Kpp$ has the so-called joint covering property, where for any $P,Q\in\Kpp$, there exists a span $P \leftarrow R \to Q$ where both legs are covering maps.
  \end{enumerate}
  For (1), surjections are the left class of an orthogonal factorisation system, where the right class consists of open embeddings. For (2), given $P,Q\in\Kpp$ we can simply take the monoidal product $P \otimes Q$, where the span is given by projection maps, which are open.

  By Lem.~6.2.20 of \emph{loc.\ cit.}, the monoid representing $\mc K$ is the endomorphism monoid of a special \emph{point} of $\mc K$, which can be constructed as the (generalised) Fraïssé limit of $J$-covering maps in the dual category $\Kpp\op$. In our case, this exactly correspond to embeddings between finite local Heyting algebras (cf.~\zcref{subsec:duality}). Hence, this coincides with the usual Fraïssé limit $\mc H$ as presented in~\zcref{exm:H}, and $\mc M$ can indeed be taken as $\End(\mc H)$. We will postpone the characterisation of topologies on $\mc M$ to~\zcref{cor:topology-on-M}.
\end{proof}

The above result immediately implies the following alternative characterisation of $\mc K$ as a classifying topos:

\begin{corollary}\label{cor:K-is-the-geometric-theory-of-H}
  The geometric theory $\mbb K$ classified by $\mc K$ (cf.~\zcref{subsec:K-as-classifying}) is the geometric theory of $\mc H$, i.e.\ its axioms are the geometric sequents true in $\mc H$.
\end{corollary}
\begin{proof}
  By construction, $\mc H$ is naturally a \emph{conservative} point of $\Cont(\mc M) \simeq \mc K$. Thus, $\mbb K$ is equivalent to the geometric theory of $\mc H$.
\end{proof}

\subsection{The Fraïssé limit of finite local Heyting algebras as a point of the K-topos}\label{subsec:fraisse-limit}

As mentioned, the Fraïssé limit $\mc H$ of finite local Heyting algebras is naturally a point of the topos $\mc K$. In fact, \citet{Ghilardi2002} has classified all the countably infinite points of $\mc K$, and there are only 2 up to isomorphism. From this classification, we can give a more concrete presentation of the Fraïssé limit $\mc H$, and its endomorphism monoid.

We first recall the classification of countable points of $\mc K$ in \emph{loc.\ cit.} We have mentioned in~\zcref{subsec:K-as-classifying} that points of $\mc K$ are all locally finite. For a countable point, it thus can be presented by a sequential colimit of finite local Heyting algebras. In this case, it is not hard to see from the site presentation $(\Kpp,J)$ that countably points of $\mc K$ corresponds dually to chains of covering maps in $\Kpp$
\[
\begin{tikzcd}
  \cdots \ar[r, two heads] & P_{i+1} \ar[r, two heads, "\pi_i"] & P_i \ar[r, two heads] & \cdots \ar[r, two heads, "\pi_0"] & P_0
\end{tikzcd}
\]
satisfying the following condition (cf.~\citet[Prop.~7.10]{Ghilardi2002}):
\begin{itemize}
  \item[$(*)$] For any $Q \surj P_i$ in $\Kpp$, there exists $j > i$ and a commutative diagram in $\Kpp$ as below,
  \[
  \begin{tikzcd}
    P_j \ar[dr, dashed] \ar[rr, two heads, "\pi"] & & P_i \\
    & Q \ar[ur, two heads]
  \end{tikzcd}
  \]
\end{itemize}
In other words, countable points of $\mc K$ are sequential colimits of embeddings of finite local Heyting algebras that are dual the chains in $\Kpp$ satisfying $(*)$.

A surjection in $\Kpp$ is \emph{expansive} in the sense of~\citet{Ghilardi2002} if it reflects the root, i.e.\ it does not map other elements beside the root to the root. Algebraically, finite rooted posets correspond to finite local Heyting algebras, which all have a penultimate element; expansion morphisms thus correspond to Heyting algebra morphisms preserving the penultimate elements. We can use this notion to classify the chains presenting points of $\mc K$, up to isomorphism, as follows:

\begin{proposition}\label{prop:fraisse-as-a-point}
  Up to isomorphism, there are only three countable points of $\mc K$, which correspond to the following cases:
  \begin{enumerate}
    \item A constant chain of singleton Kripke frames; the corresponding Heyting algebra is the initial Heyting algebra $2 = \set{0<1}$;
    \item A non-constant chain satisfying $(*)$ where all maps are expansive; the corresponding Heyting algebra is the countable point of $\mc K$ with a penultimate element, denoted as $\mc H_\star$;
    \item A non-constant chain satisfying $(*)$ where no maps are expansive; the corresponding Heyting algebra is the Fraïssé limit $\mc H$.
  \end{enumerate}
\end{proposition}
\begin{proof}
  The proof of the classification is essentially contained in~\citet[Sec.~7.5]{Ghilardi2002}, where the additional point we obtain comes from the fact that we allow the chain to be constant, i.e.\ a point of $\mc K$ can be finite. In this case, if a constant chain on $P\in\Kpp$ satisfies $(*)$, it means that any open surjection $Q \surj P$ in $\Kpp$ has a section. It is easy to see this cannot hold when there is an atom, viz.\ an immediate successor of the root, in $P$. Hence, $P$ can only be the singleton set.

  The fact that the third class of maps presents $\mc H$ follows from~\citet[Prop.~7.14]{Ghilardi2002}, where it is shown that such a chain is \emph{strong} in their sense, i.e.\ in the condition $(*)$, the factoring map $P_j \to Q$ can be chosen as a surjection as well. Dually, this is exactly the extension property making it a Fraïssé sequence.
\end{proof}

However, the Fraïssé limit essentially contains all the information on other countable points of $\mc K$ in the following sense:

\begin{proposition}
  Every countable point of $\mc K$ is a retract of $\mc H$.
\end{proposition}
\begin{proof}
  The class of finite local Heyting algebras, with embeddings between them as a subclass of maps, satisfies the condition $(\mf R)$ introduced in~\citet{Kubiś2015}. By Thm.~2.1 of \emph{ibid.}, all countable points of $\mc K$ will be a retract of the Fraïssé limit $\mc H$. 
\end{proof}

We also recall Green's relation (cf.~\zcref{subsec:monoid}). For idempotent elements $e,e'$, the three equivalence relations $\sim_L,\sim_R$ and $\sim_J$ coincide (cf.~\citet[Thm.~I.1.11]{Steinberg2016}).

\begin{corollary}
  Up to Green's equivalence, there are only three equivalence classes of idempotent elements in $\mc M$.
\end{corollary}
\begin{proof}
  Say $e \in \mc M$ is idempotent. We can split the idempotent homomorphism $e \colon \mc H \to \mc H$ and obtain a retract of $\mc H$. As a retract this will again be a point of $\mc K$, thus by~\zcref{prop:fraisse-as-a-point} there are only three possibilities up to isomorphism. 
\end{proof}

\subsection{Sheaves in the K-topos as monoidal actions}

Under the topological monoid representation $\mc K \simeq \Cont(\mc M)$, a sheaf $X$ in $\mc K$ is naturally associated with the set $X_{\mc H}$, which is the \emph{stalk} of $X$ at the point $\mc H$, equipped with the natural $\mc M$-action. We denote the corresponding stalk functor at $\mc H$ as  
\[ (-)_{\mc H} \colon \mc K \to \Set, \]
and its value on the site $(\Kpp,J)$ can be easily described as follows:

\begin{lemma}
  As a $J$-continuous flat functor on $(\Kpp,J)$, for any $P\in\Kpp$ we have
  \[ P_{\mc H} \cong \HA(\mc UP,\mc H). \]
\end{lemma}
\begin{proof}
  By~\citet[Thm.~6.2.1]{rogersthesis}, the point $\mc H$ corresponds to the following $J$-continuous flat functor on $\Kpp$,
  \[ P_{\mc H} \cong \Ind(\Kpp\op)(P,\mc H). \]
  We have seen in~\zcref{subsec:duality} that $\Ind(\Kpp\op) \simeq \HA\loc\lcf$, which is the category of locally finite local Heyting algebras. This is a full subcategory $\HA\loc\lcf \subseteq \HA$ of all Heyting algebras.
\end{proof}

More generally, we can compute the stalk functor $(-)_{\mc H} \colon \mc K \to \Set$ as follows:

\begin{proposition}\label{prop:stalk-at-H}
  For any sheaf $X\in\mc K \simeq \sh(\Kpp,J)$, the stalk at $\mc H$ can be written as 
  \[ X_{\mc H} \cong \ct_{A\subseteq\mc H}X(\spec A), \]
  where $A$ ranges over all finite sub Heyting algebras of $\mc H$. The $\mc M$-action is given as follows: for any $f \in M$, $A \subseteq \mc H$ and $x\in X(\spec A)$,
  \[ [A,x] \mapsto [fA,x|_{\spec fA}], \]
  where $A \surj fA$ is the image of $A$ under $f$, and $\spec fA \hook \spec A$ is the naturally induced embedding of rooted finite Kripke frames.
\end{proposition}
\begin{proof}
  Now $\mc H$ as a Fraïssé limit is locally finite, meaning that $\mc H \cong \ct_{A\subseteq \mc H}A$, where $A$ ranges over finite sub Heyting algebras of $\mc H$. This way, we also have 
  \[ P_{\mc H} \cong \HA(\mc UP,\mc H) \cong \ct_{A\subseteq\mc H}\HA\loc\fn(\mc UP,A) \cong \ct_{A\subseteq\mc H}\Kpp(\spec A,P). \]
  Here the second isomorphism holds since $\mc UP$ is finite. Now for a general sheaf $X$, as the stalk functor preserves all colimits, we may compute that 
  \[ X_{\mc H} \cong \ct_{x\in X(P)} P_{\mc H} \cong \ct_{A\subseteq\mc H}\ct_{x\in X(P)}\Kpp(\spec A,P) \cong \ct_{A\subseteq\mc H}X(\spec A). \]
  The second isomorphism uses the fact that colimits commute with colimits; and the third holds since 
  \[ \ct_{x\in X(P)}\Kpp(\spec A,P) \cong \mc K(\spec A,\ct_{x\in X(P)}P) \cong \mc K(\spec A,X) \cong X(\spec A). \]
  Tracing the isomorphisms, it is easy to see the $\mc M$-action on $X_{\mc H}$ is as specified above.
\end{proof}

This way, we see that the Fraïssé limit $\mc H$, as a continuous $\mc M$-set itself equipped with the natural equivariant Heyting algebra structure, is the \emph{subobject classifier} in $\Cont(\mc M)$:

\begin{corollary}\label{cor:omega-as-H}
  The subobject classifier $\Omega$ in $\mc K$ as an $\mc M$-set corresponds to the Fraïssé limit $\mc H$ itself with the canonical $\mc M$-action.
\end{corollary}
\begin{proof}
  By~\zcref{prop:stalk-at-H}, we have 
  \[ \Omega_{\mc H} \cong \ct_{A\subseteq\mc H}\Omega(\spec A) \cong \ct_{A\subseteq\mc H}A \cong \mc H. \]
  The second isomorphism holds by the computation of $\Omega$ as a sheaf in~\citet[Lem.~3.6]{YE_2026}.
\end{proof}

\begin{remark}\label{rem:classifying-subobject-M-set}
  Notice that the Heyting algebra $\mc H$ itself is by no means complete, but as the subobject classifier in $\Cont(\mc M)$, it is indeed \emph{internally complete}. This suggests that $\mc H$ indeed admits various infinitary meets and joins, coming from the structure of continuous $\mc M$-actions. For instance, from the universal property, given any $X\in\Cont(\mc M)$ and $S \subseteq X$ an invariant subset, there exists a classifying map
  \[ c_S \colon X \to \mc H \]
  sending $x\in X$ to the necessarily unique element $a\in\mc H$ such that for any $f\in\mc M$,
  \[ f\cdot x \in S \eff fa = 1. \] 
\end{remark}

\begin{remark}
  In fact, by viewing $\mc K$ as the classifying topos of the geometric theory $\mbb K$, the subobject classifier $\Omega$ is the \emph{generic model}. Hence, the result in~\zcref{cor:omega-as-H} can also be viewed in this alternative form, since the stalk of the generic model $\Omega$ at the point $\mc H$ is nothing but $\mc H$ itself.
\end{remark}

\begin{corollary}\label{cor:topology-on-M}
  The topology on $\mc M$ making the equivalence $\mc K \simeq \Cont(\mc M)$ is the pointwise convergence topology as a closed subspace of the Baire space $\mc H^{\mc H}$.
\end{corollary}
\begin{proof}
  By the characterisation of the topology on $\mc M$ in~\citet[Thm.~6.1.4]{rogersthesis}, it is the coarsest topology such that for any $X\in\mc K$, the $\mc M$-set $X_{\mc H}$ is continuous. Since $\Cont(\mc M\disc) \surj \Cont(\mc M)$ is hyperconnected, the inverse image $\Cont(\mc M) \subseteq \Cont(\mc M\disc)$ as a full subcategory is closed under subobjects and images. Hence, it suffices to make the subobject classifier $\mc H$ a continuous $\mc M$-set, as it is generating in $\Cont(\mc M)$. And by Lem.~5.1.2 of \emph{ibid.}, this means that for any $x\in\mc H$ and $f\in\mc M$, we have a clopen subset,
  \[ \mc I^f_x \coloneq \scomp{g\in\mc M}{fx = gx}. \]
  But these subsets exactly form a sub basis of the pointwise convergence topology.
\end{proof}

\subsection{The topological semi-Galois theory of profinite Heyting algebras}

The category $\IKp$ of image finite posets with p-morphisms between them is dual to the category $\Pro(\HA\fn)$ of profinite Heyting algebras (cf.~\citet{bezhanishvili_profinite_2008,YE_2026})
\[ \mc U \colon \IKp \simeq \Pro(\HA\fn)\op : \mc J, \]
where $\mc U$ takes the Heyting algebra of open subsets of an image finite poset, and $\mc J$ takes a profinite Heyting algebra to the dual poset of completely join-irreducible elements.

As shown in~\citet[Sec.~4.1]{YE_2026}, $\IKp$ is a reflective subcategory of $\mc K$ closed under filtered colimits, subobjects and image factorisation, and in fact its ex/reg-completion is equivalent to $\mc K$,
\[\begin{tikzcd}
	\IKp & {\mc K}
	\arrow[""{name=0, anchor=center, inner sep=0}, hook, from=1-1, to=1-2]
	\arrow[""{name=1, anchor=center, inner sep=0}, "{\mc J\sub_{\mc K}}"', curve={height=18pt}, from=1-2, to=1-1]
	\arrow["\dashv"{anchor=center, rotate=-90}, draw=none, from=1, to=0]
\end{tikzcd}\]
The inclusion $\IKp \hook \mc K$ simply takes an image finite poset to the representable sheaf
\[ X \mapsto \IKp(-,X) \coloneq \Kpp\op \to \Set, \]
where $\Kpp \hook \IKp$ naturally sits as a full subcategory; the reflection takes a sheaf $Y$ in $\mc K$ to the corresponding image finite poset of $\sub_{\mc K}(Y)$, which is a profinite Heyting algebra.

Under the equivalence $\mc K \simeq \Cont(\mc M)$, we can identify $\IKp$ as a full subcategory of continuous $\mc M$-sets. In fact, the description is more instructive on the side of profinite Heyting algebras:

\begin{proposition}\label{prop:image-finite-as-M-set}
  The functor taking a profinite Heyting algebra $E$ to the following $\mc M$-set
  \[ E \mapsto \HA\cont(E,\mc H), \]
  where the right hand side denote the set of continuous Heyting algebra morphisms from $E$ to $\mc H$ with $\mc H$ equipped with the discrete topology, is the following fully faithful embedding
  \[ \Pro(\HA\fn)\op \simeq \IKp \hook \mc K \simeq \Cont(\mc M). \]
\end{proposition}
\begin{proof}
  Let $E \cong \lt_{i\in I}A_i$ be a profinite Heyting algebra; equivalently $\mc JE \cong \ct_{i\in I}\spec A_i$ is the image finite poset in $\IKp\hook\mc K$. Since the stalk functor $(-)_{\mc H}$ preserves all colimits,
  \[ (\mc JE)_{\mc H} \cong \ct_{i\in I}(\spec A_i)_{\mc H} \cong \ct_{i\in I}\HA(A_i,\mc H) \cong \HA\cont(E,\mc H). \]
  The last isomorphism holds since $E \cong \lt_{i\in I}A_i$ is a profinite Heyting algebra; since $\mc H$ is discrete, any continuous map $E \to \mc H$ must factors through some projection $E \to A_i$.
\end{proof}

\begin{remark}
  The above result in particular implies that we have a faithful functor 
  \[ \HA\cont(-,\mc H) \colon \Pro(\HA\fn)\op \inj \Set, \]
  which can be viewed as a special \emph{completeness result} for profinite Heyting algebras: $\mc H$-valued continuous models suffice to distinguish terms in profinite Heyting algebras. This is not entirely hard to see since $\mc H$ is the Fraïssé limit of finite local Heyting algebras, and every finite Heyting algebra embeds into a finite local Heyting algebra by its Sierpi\'nski cone (cf.~\zcref{subsec:Heyting}). However, the strength in~\zcref{prop:image-finite-as-M-set} lies in the fact that if we furthermore record the canonical $\mc M$-action on these $\mc H$-valued continuous models, then we can indeed recover the profinite Heyting algebra, which is nothing but the lattice of invariant subsets.
\end{remark}

We end this section by characterising the full subcategory of $\IKp$ in $\mc K \simeq \Cont(\mc M)$.

\begin{proposition}\label{prop:characterise-IKp}
  For any $X\in\mc K \simeq \Cont(\mc M)$ the following are equivalent:
  \begin{enumerate}
    \item $X\in\IKp$;
    \item $X$ is a subobject of a power of $\Omega$;
    \item $X$ as an $\mc M$-set satisfies for $x\neq y\in X$, there exists $f\in\mc M$ that $\mc M(f\cdot x) \neq \mc M(f \cdot y)$.
  \end{enumerate}
\end{proposition}
\begin{proof}
  (1) $\eff$ (2): On one hand, it is shown in~\cite{YE_2026} that $\Omega$ belongs to $\IKp$, and that $\IKp$ is closed under all limits and subobjects. Hence, subobjects of powers of $\Omega$ belongs to $\IKp$. On the other hand, for any image finite set $X$, there is a natural monomorphism in $\mc K$,
  \[ X \hook \prod_{P\subseteq X}\Omega, \]
  where $P$ ranges over finite upward closed subsets of $X$. For $x\in X(Q)$, viz.\  a p-morphism $x \colon Q \to X$ for $Q\in\Kpp$, the image of $x$ is given by the family 
  \[ x \mapsto \prth{x\inv(P)}_{P\subseteq X}. \]
  This is a monomorphism because for any $x \neq y \in X(Q)$, there exists a finite upward closed subsets of $X$ containing the image of $x$ but not that of $y$, and vice versa. 

  (2) $\eff$ (3): Under the previous equivalence and~\zcref{cor:omega-as-H}, an $\mc M$-set $X$ corresponds to an image finite poset if and only points of $X$ are separated by maps from $X$ to $\mc H$. By~\zcref{rem:classifying-subobject-M-set}, this means for $x\neq y$, there exists an invariant subset $S \subseteq X$ and $f\in\mc M$ such that $f\cdot x \in S$ while $f\cdot y \not\in S$, or vice versa. The claim follows since $\mc M(f\cdot x)$ is the smallest invariant subset containing $f\cdot x$.
\end{proof}

\section{The Fraïssé limit of finite local Heyting algebras and its Esakia space}\label{sec:H}

In this section we spend some time contemplating on the structure of the Esakia space $\spec\mc H$ of the Fraïssé limit $\mc H$ of finite local Heyting algebras. Later in~\zcref{sec:M} we will use this to study more closely the topological monoid $\mc M$. 

\subsection{The tree order}

The first observation is that the order on $\spec\mc H$ is a \emph{tree} order. To see this, first observe the following embedding property of finite local Heyting algebras:

\begin{lemma}\label{lem:embed-into-tree}
  Any finite local Heyting algebra $A$ admits an embedding $A \subseteq B$ into another finite local Heyting algebra, where $\spec B$ is a tree.
\end{lemma}
\begin{proof}
  By construction, $\spec A$ is a finite Kripke frame with a root $\mf r$. Let $T$ be the tree unravel of strict paths in $\spec A$ starting from the root: 
  \begin{itemize}
    \item objects in $T$ are finite paths $\mf r < \mf p_1 < \cdots < \mf p_n$ in $\spec A$;
    \item the order in $T$ is the prefix order of paths.
  \end{itemize}
  By construction since $\spec A$ is finite, its tree unravelling $T$ is a finite tree. The projection $T \surj \spec A$, sending a path to its end point, is thus naturally a surjective p-morphism. Hence, $A \subseteq \mc UT$ is the desired extension.
\end{proof}

\begin{theorem}\label{thm:spec-H-tree-order}
  The order on $\spec\mc H$ is a tree order, i.e.\ it has a root $\mf r$ corresponding to the minimal prime ideal $\set{1}$, and for any $\mf p\in\spec\mc H$, $\cv\mf p$ is linear.
\end{theorem}
\begin{proof}
  Since $\mc H$ is local, $\mf r = \set{1}$ is indeed a prime filter and thus is the root in $\spec\mc H$. Since every $\mf p\in\spec\mc H$ is contained in some maximal element $\mf m$, to show $\spec\mc H$ is a tree it suffices to show that if $\mf p,\mf q$ are incomparable then there cannot be a maximal filter $\mf m$ containing both of them. For this it suffices to show that there exists some surjective p-morphism $\spec\mc H \surj T$ to a tree $T$, where the image of $\mf p,\mf q$ are still distinct in $T$. 
  
  To this end, we can find $a,b\in\mc H$ such that $a\in\mf p$ while $a\not\in\mf q$, and $b\in\mf q$ while $b\not\in\mf p$. Let $A$ be the finite local Heyting algebra generated by $a,b$ in $\mc H$. By~\zcref{lem:embed-into-tree}, we can embed $A$ into $B$ where $\spec B$ has a tree order. Since $\mc H$ is homogeneous, we may assume $A \subseteq B \subseteq \mc H$. By Esakia duality, we have a surjective p-morphism $\spec H \surj \spec B$, where the images of $\mf p,\mf q$ are simply given by $\mf p\cap B$ and $\mf q\cap B$. By construction, $\mf p\cap B$ and $\mf q\cap B$ are still incomparable in $\spec B$, since they disagree on $a,b\in B$.
\end{proof}

\begin{remark}[The Esakia space as a projective Fraïssé limit]
  From the proof of~\zcref{thm:spec-H-tree-order}, one can also show that $\spec\mc H$ is in fact the \emph{projective Fraïssé limit}, in the sense of~\citet{irwin2006projective}, of finite trees with surjective p-morphisms between them. 
\end{remark}

\begin{corollary}\label{cor:completely-normal}
  $\mc H$ is \emph{completely normal} in the sense of~\citet{wehrung2019spectral}, i.e.\ for any $a,b\in\mc H$, there exists $x,y\in\mc H$ such that 
  \[ a \vee b = a \vee y = x \vee b, \quad x \wedge y = 0. \]
\end{corollary}
\begin{proof}
  This is well-known to be equivalent to $\spec\mc H$ has a forest order; see e.g.~\citet{ploscica_monotone-cevian_2025}. 
\end{proof}

\subsection{Enough branching}\label{subsec:enough-branching}

In fact, $\spec\mc H$ is a very special tree order, where each point lies in sufficiently many branches. Let $(\spec\mc H)_{\max} \subseteq \spec\mc H$ be the subspace of maximal points; this is in fact a closed subspace (cf.~\citet[Sec.~3]{grilletti_esakia_2024}). Precisely, we show that every point in $\spec\mc H$ is determined by the set of maximal points extending it. This relies on an algebraic observation on $\mc H$. 

We say $a\in\mc H$ is $\dneg$-closed, or simply closed, if $a = \dneg a$; the subset of non-trivial closed elements will be denoted as $\mc R$, 
\[ \mc R \coloneq \scomp{a\in\mc H}{\neg\neg a = a \conjt a \neq 0,1}. \]
The following lemma shows that $\mc H$ is generated by $\mc R$ as a distributive lattice:

\begin{lemma}\label{lem:H-regular}
  Every $0<a<1$ in $\mc H$ is a binary join of elements in $\mc R$.
\end{lemma}
\begin{proof}
  Let $0<a<1\in\mc H$. Let $A$ be the subalgebra generated by $a$. Consider the set,
  \[ B \coloneq \scomp{(x,y)\in A \times A}{x \vee a = y \vee a}. \]
  By construction $B$ is a sub distributive lattice of $A \times A$, hence itself a finite Heyting algebra. It is also local because $A$ is local, and by construction a pair $(x,y)\in B$ with either $x$ or $y$ being $1$ must be $(1,1)$ itself, since $a \neq 1$. Furthermore, we have a diagonal embedding $A \inj B$ which is a Heyting algebra morphism, because implications of the diagonal in $A \times A$ lies actually in $B$. Since $\mc H$ is homogeneous, we obtain an embedding $A \subseteq B \subseteq \mc H$. Now consider the elements $(0,a),(a,0)\in B$. By construction,
  \[ (0,a) \vee (a,0) = (a,a), \]
  which is the image of $a\in A$ in $B$. We may furthermore observe that in $B$,
  \[ \neg(a,0) = (\neg a,a \vee \neg a), \quad \dneg(a,0) = (a,0). \]
  The first identity holds since to annihilate $(a,0)$, the second coordinate can be arbitrary, and the maximal value the first coordinate can be is $\neg a$; this then forces the second coordinate to be $a \vee \neg a$ by construction of $B$. For the second identity, to annihilate $(\neg a,a\vee\neg a)$, the second coordinate can only be $0$; this forces the first coordinate to lie below $a$, and thus the maximal value is $a$ itself. By symmetry, $(0,a),(a,0)$ are closed in $B$, thus also in $\mc H$. Thus, $a\in\mc H$ is the join of two closed elements.
\end{proof}

\begin{remark}[Completely Heyting algebras]\label{rem:complete-regular}
  Following~\citet{grilletti_esakia_2024}, a Heyting algebra is \emph{regular} if it is generated by its closed elements as a \emph{Heyting algebra}. \zcref{lem:H-regular} shows that $\mc H$ satisfies a much stronger property, i.e.\ it is generated by its closed elements as a distributive lattice. We may call such a Heyting algebra \emph{completely regular}.
\end{remark}

\begin{theorem}\label{thm:prime-determined-by-maximal}
  For any prime filter $\mf p\in\spec\mc H$,
  \[ \mf p = \bigcap_{\mf p \le \mf m} \mf m, \]
  where $\mf m$ ranges over maximal filters in $\mc H$. In particular, an element $\mf p\in\spec\mc H$ is completely determined by the subspace of $(\spec\mc H)_{\max}$ extending $\mf p$.
\end{theorem}
\begin{proof}
  We first show that for any closed element $a\in\mc R$, $a \in \mf p$ if and only if $a\in\mf m$ for all $\mf p \le \mf m$. The only if direction is trivial. For the if direction, suppose $a \not\in \mf p$. Then $\mf p \cup \set{\neg a}$ generates a proper filter; otherwise there exists some $b\in\mf p$ such that 
  \[ b \wedge \neg a = 0, \]
  which implies $b \le \neg\neg a = a$, contradictory to the fact that $a \not\in\mf p$. By Zorn's lemma, we may then choose a maximal filter $\mf m$ extending $\mf p \cup \set{\neg a}$. Since $\mf m$ is maximal and $\neg a \in \mf m$, we also have $a \not\in\mf m$. Now by~\zcref{lem:H-regular}, for any $0<a<1$ we can write it as $a = a_0 \vee a_1$ with $a_0,a_1 \in \mc R$. The claim holds by observing that $a\in \mf p$ if and only if $a_0 \in \mf p$ or $a_1 \in \mf p$.
\end{proof}

We can also characterise the topology on this subspace as follows:

\begin{proposition}\label{prop:max-cantor}
  The closed subspace $(\spec\mc H)_{\max} \subseteq \spec\mc H$ of maximal points is homeomorphic to the Cantor space. 
\end{proposition}
\begin{proof}
  Notice that a maximal filter on $\mc H$ is equivalently a Heyting morphism $\mc H \to 2$ and $(\spec\mc H)_{\max} \cong \HA(\mc H,2)$ can also be viewed as a closed subspace of $2^{\mc H}$ with the product topology. As $\mc H$ is countably infinite, this makes $(\spec\mc H)_{\max}$ compact, zero-dimensional, and metrisable. By Brouwer's characterisation of the Cantor space, it suffices to show there are no isolated points in $(\spec\mc H)_{\max}$. To this end, consider a maximal filter $\mf m$ on $\mc H$. A basic clopen subset $\mc O$ of $\mf m$ is given by a finite subalgebra $A \subseteq \mc H$ with 
  \[ \mc O \coloneq \scomp{\mf n}{\mf n \cap A = \mf m \cap A}. \]
  To show $\mc O$ is not a singleton subset, consider the following finite local Heyting algebra,
  \[ B \coloneq \qsi{A \times A}. \]
  We then have an embedding $A \inj A \times A \inj \qsi{A \times A} = B$, which by $\mc H$ being homogeneous we have $A \subseteq B \subseteq \mc H$. Consider the following maximal filters $\mf n_0,\mf n_1$ on $B$,
  \begin{align*}
    \mf n_0 &= \set{\star} \cup \scomp{(a,b)\in A \times A}{a\in\mf m}, \\
    \mf n_1 &= \set{\star} \cup \scomp{(a,b)\in A \times A}{b\in\mf m}.
  \end{align*}
  By construction it is easy to see they are maximal filters on $B$, and they are distinct, since $(0,1)\in\mf n_1$ while $(0,1)\not\in\mf n_0$. Furthermore, by restricting along the diagonal $A \inj B$, they both coincide with the maximal filter $\mf m \cap A$ on $A$. We may then extends $\mf n_0,\mf n_1$ on $B$ to the entire Fraïssé limit $\mc H$, which we still denote as $\mf n_0,\mf n_1$. They by construction are distinct, and both belong to $\mc O$. This shows there are no isolated points in $(\spec\mc H)_{\max}$.
\end{proof}

\section{The topological monoid representing the K-topos}\label{sec:M}

In this section we study the properties of the topological endomorphism monoid $\mc M$ of the Fraïssé limit $\mc H$.

\subsection{Failure of compactness}\label{subsec:failure-of-compact}

Notice that $\mc M$ as the endomorphism monoid of $\mc H$ is \emph{zero-dimensional}, since it is a closed subspace of the Baire space $\mc H^{\mc H}$. However, $\mc M$ fails to be compact. In fact, its closed subspace $\mc G$ of automorphism groups of $\mc H$ fails to be compact. To show this, it suffices to show that there exists an infinite continuous transitive $\mc G$-set, as if $\mc G$ were compact then every continuous transitive $\mc G$-set must be finite.

For this task, consider the non-trivial $\dneg$-dense, or simply dense, elements in $\mc H$, 
\[ \mc D \coloneq \scomp{a\in\mc H}{\neg\neg a = 1 \conjt a \neq 1}. \]
We show this is an infinite orbit of $\mc G$:

\begin{proposition}\label{prop:not-compact}
  $\mc D$ is an infinite continuous $\mc G$-orbit. Hence, $\mc M$ or $\mc G$ are not compact.
\end{proposition}
\begin{proof}
  For any $a\in \mc D$, it generates the subalgebra $\pair{a} = \set{0<a<1}$, which are all isomorphic to each other. Hence, since $\mc H$ is ultrahomogeneous (cf.~\zcref{subsec:fraisse}), $\mc D$ forms an orbit in $\mc H$ under the actions in $\mc G$. This also implies the action is continuous. To show $\mc D$ is infinite, we construct an infinite chain in $\mc D$ as follows:
  \begin{itemize}
    \item Pick any dense element in $\mc D$ by the fact that the linear Heyting algebra $\set{0 < x_0< 1}$ embeds into $\mc H$ by being universal; the image of $x_0$, denoted as $a_0$, by construction is dense in $\mc H$.
    \item To construct $a_{n+1}$, consider the following diagram,
    \[
    \begin{tikzcd}
      \set{0<x_0<\cdots<x_n<1} \ar[d, tail] \ar[r, "\pair{a_0,\cdots,a_n}", tail] & \mc H \\
      \set{0<x_0<\cdots<x_n<x_{n+1}<1} \ar[ur, tail, "\pair{a_0,\cdots,a_n,a_{n+1}}"', dashed]
    \end{tikzcd}
    \]
    The vertical map is an embedding between local Heyting algebras, and the horizontal map is defined by induction. Since $\mc H$ is homogeneous, there exists an embedding indicated by the dashed arrow, which shows $a_n < a_{n+1}$. By construction, $a_{n+1}$ is dense as well. 
  \end{itemize}
  This gives us a chain $a_0 < a_1 < \cdots$ in $\mc D$.
\end{proof}

\begin{remark}
  However, even though $\mc M$ is not compact, hence not profinite, it is still \emph{pro-discrete}. By construction $\mc H = \bigcup_{n\in\omega}A_n$ is the union of a sequence of finite local Heyting algebras, and we have 
  \[ \mc M \cong \HA(\mc H,\mc H) \cong \lt_{n\in\omega}\HA(A_n,\mc H). \]
  The pro-discrete topology coincides with the pointwise convergence topology on $\mc M$.
\end{remark}

\subsection{The kernel quotient}

Although $\mc M$ is not compact, it does have a compact quotient. A useful invariant on an endomorphism of $\mc H$ is its \emph{kernel}; the quotient under the equivalence relation generated by having the same kernel actually lets us identify $\spec\mc H$, the Esakia space of $\mc H$, as a quotient of $\mc M$:

\begin{theorem}\label{thm:kernel-quotient}
  Taking a map in $\mc M$ to its kernel gives an open surjection 
  \[ \ker \colon \mc M \surj \spec\mc H. \]
\end{theorem}
\begin{proof}
  First notice that $\ker(f)$ is a prime filter for any $f\in\mc M$ since $\mc H$ is local. For $a\in\mc H$, recall $\rg a = \scomp{\mf p\in\mc H}{a \in \mf p}$ is the generating clopen subset of $\spec\mc H$ determined by $a$. By construction,
  \[ \ker\inv(\rg a) = \scomp{f\in\mc M}{f(a) = 1}, \]
  which is clopen in the pointwise convergence topology, and thus $\ker$ is continuous.

  To show it is a surjection, take any prime filter $\mf p\in\spec\mc H$. Consider the localisation $\mc H_\mf p$. This by construction is again a countable locally finite local Heyting algebra, and thus it embeds into $\mc H$ (cf.~\zcref{rem:extended-universality}). By composing with the quotient map $\mc H \surj \mc H_\mf p \inj \mc H$, we obtain an endomorphism whose kernel is exactly $\mf p$.

  Finally, a basis of the pointwise convergence topology on $\mc M$ can be chosen as follows: for any finite local Heyting algebra $A$ and any morphism $x \colon A \to \mc H$, we have a basic open $\mc O_x \coloneq \scomp{f\in\mc M}{f|_A = x}$. It then suffices to show this has an open image. We claim
  \[ \ker(\mc O_x) = \scomp{\mf p\in\spec\mc H}{\mf p \cap A = x\inv(1)}. \]
  The right hand side is clopen in $\spec\mc H$ because $A$ is finite. To show the equality, it suffices to show if $\mf p\cap A = x\inv(1)$, then there exists $f\in\mc M$ that $f|_A = x$ and $f\inv(1) = \mf p$. By $\ker$ being a surjection, we have $g$ that $\ker(g) = \mf p$. This way, $g\inv(1) \cap A = \mf p \cap A = x\inv(1)$, which means $g|_A$ and $x$ have the same kernel. It follows that their images of $A$ in $\mc H$ are isomorphic. By $\mc H$ being ultrahomogeneous, there is an automorphism $u$ of $\mc H$ extending that isomorphism on $A$. Hence, $ug|_A = h$. 
\end{proof}

\begin{remark}[The kernel quotient]\label{rem:kernel-quotient}
  In particular, $\ker$ being open surjective implies that it is a \emph{quotient map} of topological spaces, and thus we call it the \emph{kernel quotient}.
\end{remark}

\subsection{Zeros and maximal ideals}

It is then instructive to study the fibres of the kernel quotient $\ker$. What is special about the maximal points in $\spec\mc H$ is that their fibres for the kernel quotient $\ker \colon \mc M \surj \spec\mc H$ are all \emph{singletons}, and corresponds to \emph{right zeros} of $\mc M$. The subspace of right zeros $\mc Z \subseteq\mc M$ is defined as follows,
\[ \mc Z \coloneq \scomp{z\in\mc M}{\fa f{\mc M} fz = z}. \]
In other words, $z\in\mc Z$ if and only if the singleton set $\set{z}$ is a left ideal of $\mc M$. Thus, ideals in $\mc Z$ are minimal.

\begin{proposition}\label{prop:right-zero-and-maximal}
  For $\mf p\in\spec\mc H$, its fibre over $\ker$ is a singleton if and only if $\mf p\in(\spec\mc H)_{\max}$. This restricts to a homeomorphism between two closed subsets,
  \[ \ker \colon \mc Z \cong (\spec\mc H)_{\max}. \]
\end{proposition}
\begin{proof}
  First notice that if $\ker(z) \in (\spec\mc H)_{\max}$, $z$ must be factored as follows,
  \[ z \colon \mc H \surj \mc H_{\ker z} \cong 2 \subseteq \mc H. \]
  Hence, $z$ is valued in $\set{0,1} \subseteq \mc H$, and is completely determined by its kernel. This shows the fibre of $\ker$ at $\mf m\in(\spec\mc H)_{\max}$ are all singletons.
  
  It then suffices to show that $\ker\inv((\spec\mc H)_{\max}) = \mc Z$. If $z\in\mc M$ is valued in $\set{0,1} \subseteq \mc H$, then it belongs to $\mc Z$ since any endomorphism $f\in\mc M$ fixes $0,1$, and $fz = z$. On the other hand, any $z\in\mc Z$ must be valued in $2 \subseteq \mc H$. We may simply choose any maximal filter $\mf m$ of $\mc H$, with corresponding endomorphism $z_{\mf m}\in\mc Z$. By definition $z_{\mf m}z = z$; since $z_{\mf m}$ has values in $2 \subseteq \mc H$, so does $z$.

  By~\zcref{thm:kernel-quotient}, the kernel quotient $\ker \colon \mc M \surj \spec\mc H$ is open, and thus its pullback $\ker \colon \mc Z = \ker\inv((\spec\mc H)_{\max}) \to (\spec\mc H)_{\max}$ is also open; any continuos open bijection is a homeomorphism.
\end{proof}

Under the homeomorphism $\mc Z \cong (\spec\mc H)_{\max}$, we see that the kernel quotient $\ker$ can also be described completely in the structure of the topological monoid $\mc M$, by looking at the relative Green's relation induced by $\mc Z$ (cf.~\zcref{subsec:monoid}). Notice that $\mc Z$ is in fact a closed two-sided ideal in $\mc M$: it is a left ideal because every $z\in\mc Z$ is a singleton left ideal; it is a right ideal because by the proof of~\zcref{prop:right-zero-and-maximal}, $z\in\mc Z$ if and only if $z$ is valued in $\set{0,1}$. Hence, $\mc Z$ induces a right congruence $\sim^{\mc Z}_L$ on $\mc M$, given by 
\[ f \sim^{\mc Z}_L g \qeff \mc Zf = \mc Zg. \]

\begin{proposition}
  For any $f,g\in\mc M$,
  \[ f \sim^{\mc Z}_L g \qeff \ker f = \ker g. \]
  In particular, the kernel quotient coincides with the quotient under the right congruence $\sim^{\mc Z}_L$,
  \[ \ker \colon \mc M \surj \mc M/\mathmbox{\sim^{\mc Z}_L} \cong \spec\mc H. \]
\end{proposition}
\begin{proof}
  Since $\mc Z$ is a two-sided ideal, for any $f\in\mc Z$ we have $\mc Zf \subseteq \mc Z$. Under the isomorphism $\mc Z \cong (\spec\mc H)_{\max}$, the subset $\mc Zf$ is the following subset of maximal filters,
  \[ \mc Zf \cong \scomp{\mf m}{\ker f \le \mf m}. \]
  Indeed, if $\ker f \le \mf m$, then $z_{\mf m}f = z_{\mf m}$ for the endomorphism corresponding to $\mf m$; on the other hand, $\ker f \le \ker(zf)$ for all $z\in\mc Z$. Hence, $\mc Zf = \mc Zg$ if and only if $\ker f,\ker g$ lies below the same set of maximal filters, and by~\zcref{thm:prime-determined-by-maximal} this exactly means $\ker f = \ker g$.
\end{proof}

\subsection{Closed left ideals and filters}

We then aim to show that this induces a one-to-one dual correspondence between filters on $\mc H$ and closed left ideals of $\mc M$. We first observe that the closure of principle left ideals in $\mc M$ are controlled by the kernel quotient:

\begin{lemma}\label{lem:closed-ideal-kernel}
  For any $f\in\mc M$, we have 
  \[ \ov{\mc Mf} = \scomp{g\in\mc M}{\ker f \le \ker g}. \]
\end{lemma}
\begin{proof}
  On one hand, since $\ker f \le \ker(hf)$ for any $h\in\mc M$, this implies that the image of $\mc Mf$ lies in $\dv\ker f$ in $\spec\mc H$, which is a closed subset. Hence, $\ker(\ov{\mc Mf}) \subseteq \dv\ker f$, since $\ker$ is continuous.

  On the other hand, suppose $f,g\in \mc M$ and $\ker f \le \ker g$. We claim that $g\in\ov{\mc Mf}$. In the pointwise convergence topology, we have
  \[ g \in \ov{\mc Mf} \qeff \forall A\subseteq \mc H.\, \ex h{\mc M} g|_A = (hf)|_A, \]
  where $A$ ranges over finite subalgebras of $\mc H$. Since $\ker f \le \ker g$, the map $fa \mapsto ga$ is a well-defined homomorphism between the images 
  \[ h \colon f(A) \surj g(A). \]
  Since $\mc H$ is homomorphism-homogeneous (cf.~\zcref{rem:homo-homo} and~\zcref{exm:H}), this map extends to an endomorphism $h$ on $\mc H$. This shows $g|_A = (hf)|_A$, and thus $g\in\ov{\mc Mf}$.
\end{proof}

It is well-known that closed upsets of $\spec\mc H$ corresponds to filters on $\mc H$, where a filter $F$ corresponds to the closed upsets $\mc C_F$ of those prime filters containing $F$. We then have the following result:

\begin{theorem}\label{thm:closed-ideal-filter}
  The inverse image of the kernel quotient $\ker \colon \mc M \surj \spec\mc H$ induces a dual isomorphism between closed upsets of $\spec\mc H$, or filters on $\mc H$, and closed left ideals of $\mc M$,
  \[ \ker\inv \colon \Fil(\mc H)\op \cong \Idl^c_l(\mc M). \]
\end{theorem}
\begin{proof}
  First notice that for any filter $F$ on $\mc H$, 
  \[ \ker\inv(\mc C_F) = \scomp{f\in\mc M}{F \le \ker f} = \bigcap_{a\in F}\scomp{f\in\mc M}{fa = 1}, \]
  which is a closed subset in $\mc M$. As $\ker f \le \ker(gf)$ for any $g\in\mc M$, this is indeed a left ideal in $\mc M$. Furthermore, as $F$ is the intersection of all prime filters containing it, and as the kernel quotient $\ker$ is surjective by~\zcref{thm:kernel-quotient}, it follows that the map $\ker\inv$ is injective. Hence, it suffices to show it is also surjective. 
  
  \zcref{lem:closed-ideal-kernel} implies that for any closed left ideal $I$ in $\mc M$, $\ker\inv(\ker(I)) = I$. Since $\ker$ is a quotient map (cf.~\zcref{rem:kernel-quotient}), $I$ being closed implies that $\ker(I)$ is closed. Hence, it suffices to show $\ker(I)$ is upward closed. For any $f\in I$, suppose $\ker f \le \mf p$ for some $\mf p\in\spec\mc H$. By~\zcref{thm:kernel-quotient}, there exists some $g\in\mc M$ that $\ker g = \mf p$. By~\zcref{lem:closed-ideal-kernel} again, $g\in\ov{\mc Mf} \subseteq I$, and thus $\ker(I)$ is upward closed. 
\end{proof}

\begin{corollary}\label{cor:clopen-left-ideal}
  Under the isomorphism in~\zcref{thm:closed-ideal-filter}, $\mc H$ identified as principle filters are isomorphic to clopen left ideals of $\mc M$,
  \[ \ker\inv \colon \mc H \cong \Idl^{cp}_l(\mc M). \]
\end{corollary}
\begin{proof}
  Again, a filter as a closed upset in $\spec\mc H$ is principle if and only if clopen. Since $\ker$ is a quotient map, being open and closed are reflected by $\ker\inv$.
\end{proof}

\begin{remark}
  For any discrete monoid $M$, it follows from~\citet[Sec.~2.1.1]{rogersthesis} that the subobject classifier in $\Cont(M)$ can be identified as left ideals of $M$. For our topological monoid $\mc M$, recall $\mc H$ is the subobject classifier in $\Cont(\mc M)$ (cf.~\zcref{cor:omega-as-H}), and the correspondence now is between $\mc H$ and \emph{clopen} left ideals of $\mc M$. Such a description cannot hold for an arbitrary topological monoid, and it might be interesting to classify the general class for which this characterisation applies.
\end{remark}

\section{Model completion of local Heyting algebras and uniform interpolation}\label{sec:model-completion}

The Fraïssé limit $\mc H$ cannot be existentially closed among all Heyting algebras, since by construction it is \emph{local}. In particular, the embedding $\mc H \inj \mc H \times \mc H$ extends $\mc H$ with a solution of the quantifier free statement $x \vee y = 1 \wedge x \neq 1 \wedge y \neq 1$, by the two pairs $(0,1)$ and $(1,0)$, which cannot has a solution in $\mc H$ because $\mc H$ is local. 

However, we will see that $\mc H$ \emph{is} existentially closed among all local Heyting algebras. In fact, the first-order theory $\LH$ of local Heyting algebras admits a \emph{model completion}, and we will see that this is equivalent to IPC having uniform interpolation. In this case, $\mc H$ is the prime existentially closed model.

\subsection{Local Heyting algebras have a model completion}

In this subsection we will assume uniform interpolation for IPC (cf.~\zcref{subsec:uniform-interpolation}), and derive that the first-order theory $\LH$ of local Heyting algebras has a model completion. 

Recall the Sierpiński cone $\qsi A$ of a Heyting algebra $A$ mentioned in~\zcref{subsec:Heyting}. It is not hard to see that the operations in $\qsi A$ can be defined in terms of that of $A$ with $\star$ added as a new constant. This gives the following simple observation:

\begin{lemma}\label{lem:term-in-artin-glueing-back}
  For any Heyting term $t(\ov x,y)$, there exists a quantifier free formula $\tau_t(\ov x)$ such that for any Heyting algebra $A$ and $\ov a \in A$,
  \[ A \models \tau_t(\ov a) \qeff t_{\qsi A}(\ov a,\star) \neq 1. \]
\end{lemma}
\begin{proof}
  How the added element $\star$ in $\qsi A$ interacts with other elements in $A$ is expressible as follows: for any $a\in A$,
  \[ a \wedge \star = 
  \begin{cases}
    a & a < 1 \\
    \star & a = 1
  \end{cases}
  \]
  and similarly for $\vee$. For implication, we also have 
  \[
  a \to \star =
  \begin{cases}
    1 & a < 1 \\
    \star & a = 1
  \end{cases}, \quad 
  \star \to a = 
  \begin{cases}
    a & a < 1 \\
    1 & a = 1
  \end{cases}
  \]
  Hence, the equalities and inequalities in $\qsi A$ can be completely reduced to equalities and inequalities in $A$, with $\star$ added as a parameter.
\end{proof}

We then use this to construct the model completion of $\LH$ as follows. We first observe the following simple fact:

\begin{lemma}\label{lem:literal-normal-form}
  Over $\LH$, any semi-cartesian formula is equivalent to one of the form 
  \[ t(\ov x) = 1 \wedge s(\ov x) \neq 1 \]
  for some Heyting terms $t,s$.
\end{lemma}
\begin{proof}
  Notice that over the theory of Heyting algebras, we can already convert an equality to an equality with $1$,
  \[ t_0 = t_1 \qeff t_0 \eq t_1 = 1, \]
  Hence, equalities and inequalities can all be converted to those with $1$. For two terms $t_0(\ov x),t_1(\ov x)$, over the theory of Heyting algebras we already have 
  \[ t_0(\ov x) = 1 \wedge t_1(\ov x) = 1 \qeff t_0(\ov x) \wedge t_1(\ov x) = 1. \]
  Hence, we may collect conjunctions of atomic formulas as a single equality with $1$. For inequalities, over $\LH$ we also have 
  \[ s_0(\ov x) \neq 1 \wedge s_1(\ov x) \neq 1 \qeff s_0(\ov x) \vee s_1(\ov x) \neq 1. \]
  Hence similarly, negated atomic formulas can be collected as one inequality with $1$.
\end{proof}

\begin{proposition}\label{prop:uniform-interpolation-lemma}
  Assuming uniform interpolation for IPC. For any finite semi-cartesian formula $\varphi(\ov x,\ov y)$, there is a quantifier free formula $\ms E_{\ov x}\varphi(\ov y)$ such that for any local Heyting algebra $A$ and $\ov a\in A$, 
  \[ \varphi(\ov x,\ov a) \text{ has a solution in a local extension of $A$} \qeff A \models \ms E_{\ov x}\varphi(\ov a). \]
\end{proposition}
\begin{proof}
  By~\zcref{lem:literal-normal-form}, we may assume $\varphi$ is of the form
  \[ \varphi(\ov x,\ov y) \qeff t(\ov x,\ov y) = 1 \wedge s(\ov x,\ov y) \neq 1 \]
  for some terms $t,s$. Now consider the Heyting term below with some fresh variable $z$,
  \begin{equation}\label{eq:explicit-deciding-term}
    r(\ov y,z) \coloneq \ms A_{\ov x}(t(\ov x,\ov y) \to (s(\ov x,\ov y) \vee z)),
  \end{equation}
  which exists by uniform interpolation. This means that for any Heyting algebra $H$ and $\ov b,c\in H$,
  \begin{equation}\label{eq:uni-r}
    r_H(\ov b,c) = 1 \qeff t_{H[\ov x]}(\ov x,\ov b) \le s_{H[\ov x]}(\ov x,\ov b) \vee c.
  \end{equation}
  We claim that $\varphi(\ov x,\ov a)$ has a solution in a local extension of $A$ if and only if $r_{\qsi A}(\ov a,\star) \neq 1$. 
  
  For the only if direction, suppose there exists a local extension $A \subseteq B$ and $\ov b\in B$ such that $B \models \varphi(\ov b,\ov a)$. By construction, this means that 
  \[ t_B(\ov b,\ov a) = 1, \quad s_B(\ov b,\ov a) < 1. \]
  Take the Sierpi\'nski cones and obtain $\qsi A \subseteq \qsi B$; consider the induced map $f \colon \qsi A[\ov x] \to \qsi B$ by sending $\ov x$ to $\ov b$. Under the embedding $B \subseteq \qsi B$, we have
  \[ f(t_{\qsi A[\ov x]}(\ov x,\ov a)) = t_{B}(\ov b,\ov a) = 1, \quad f(s_{\qsi A[\ov x]}(\ov x,\ov a) \vee \star) = s_{B}(\ov b,\ov a) \vee \star = \star. \]
  It follows that 
  \[ t_{\qsi A[\ov x]}(\ov x,\ov a) \not\le s_{\qsi A[\ov x]}(\ov x,\ov a) \vee \star, \]
  which by~\eqref{eq:uni-r} implies $r_{\qsi A}(\ov a,\star) \neq 1$. 

  For the if direction, suppose $r_{\qsi A}(\ov a,\star) \neq 1$. Then by~\eqref{eq:uni-r} again, this means that 
  \[ t_{\qsi A[\ov x]}(\ov x,\ov a) \not\le s_{\qsi A[\ov x]}(\ov x,\ov a) \vee \star. \]
  There then is a prime filter $\mf p$ of $\qsi A[\ov x]$ such that $t_{\qsi A[\ov x]}(\ov x,\ov a) \in \mf p$ and $s_{\qsi A[\ov x]}(\ov x,\ov a),\star \not\in \mf p$. Consider the localisation $B\coloneq \qsi A[\ov x]_{\mf p}$. We see that $\qsi A \cap \mf p = \set{1}$, since $\star \not\in\mf p$. It follows that $\qsi A$ still embeds into the quotient $\qsi A \subseteq B$. By construction, it follows that $t_B(\ov x,\ov a) = 1$ and $s_B(\ov x,\ov a) \neq 1$. Hence, $\varphi(\ov x,\ov a)$ has a solution in the local extension $B$ of $A$.

  Now we may complete the entire proof by invoking~\zcref{lem:term-in-artin-glueing-back}, where we then have 
  \[ \varphi(\ov x,\ov a) \text{ has a solution in a local extension of } A \qeff A \models \tau_r(\ov a). \]
  In other words, we can take $\ms E_{\ov x}\varphi(\ov y)$ to be $\tau_r(\ov y)$ with $r$ defined in~\eqref{eq:explicit-deciding-term}.
\end{proof}

\begin{theorem}\label{thm:LH-has-model-completion}
  Assuming uniform interpolation for IPC, $\LH$ has a model completion $\LH^*$.
\end{theorem}
\begin{proof}
  We claim that the model completion $\LH^*$ can be axiomatised as follows: for any semi-cartesian $\varphi(\ov x,\ov y)$, we add the following axiom
  \begin{equation}\label{eq:axiom-naive}
    \forall\ov y.\, \ms E_{\ov x}\varphi(\ov y) \to \exists\ov x.\, \varphi(\ov x,\ov y).
  \end{equation}
  By~\zcref{prop:uniform-interpolation-lemma}, it follows immediately that $\LH^*$ is the theory of existentially closed local Heyting algebras. Since $\LH$ is a universal theory, this implies $\LH^*$ is its model companion. To show it is the model completion, it suffices to show $\LH^*$ has quantifier elimination; but this follows immediately from the axiomatisation~\eqref{eq:axiom-naive} as well, since by construction we always have $\exists\ov x.\varphi(\ov x,\ov y) \to \ms E_{\ov x}\varphi(\ov y)$, thus they are provably equivalent over $\LH^*$. Now this implies every formula $\exists\ov x.\varphi(\ov x,\ov y)$ with $\varphi(\ov x,\ov y)$ semi-cartesian is equivalent to a quantifier free one, and thus $\LH^*$ has quantifier elimination.
\end{proof}

\begin{corollary}\label{cor:H-is-the-prime-existentially-closed-model}
  The Fraïssé limit $\mc H$ is the unique countable, locally finite, existentially closed local Heyting algebra. In fact, $\mc H$ is the prime model of $\LH^*$. 
\end{corollary}
\begin{proof}
  This follows from the proof of~\zcref{prop:fraisse-as-a-point} that the Fraïssé chain presenting $\mc H$ is a strong chain, and from~\citet[Prop.~7.16]{Ghilardi2002}; though the result there is stated for equational theories, it also holds for universal theories. 
\end{proof}

\begin{remark}[The connection between $\LH^*$ and $\mbb K$]
  Notice that~\zcref{cor:H-is-the-prime-existentially-closed-model} implies that $\LH^*$ is the first-order theory of $\mc H$. The reader can compare with~\zcref{cor:K-is-the-geometric-theory-of-H}, which states that the geometric theory $\mbb K$ classified by $\mc K$ is the geometric theory of $\mc H$. Hence, in particular, $\mbb K$ and $\LH^*$ have the same of theorems of \emph{coherent sequents} in the language of Heyting algebras.
\end{remark}

\subsection{Uniform interpolation from model completion of local Heyting algebras}

Let us now suppose that the theory $\LH$ of local Heyting algebras have a model completion. In this subsection we derive uniform interpolation from the existence of a model completion $\LH^*$ of $\LH$. In fact, we will show the result in~\citet{VGOOL201869}, which states that Esakia morphisms between finitely presented Esakia spaces are all open maps. 

The crucial observation is that the type spaces of $\LH^*$ coincide with the Esakia spaces of finitely generated free Heyting algebras. 

\begin{theorem}\label{thm:type-space-are-esakia}
  For any $n\in\omega$, the type space $S_n(\LH^*)$ is isomorphic to $\spec H[n]$, where $H[n]$ is the free Heyting algebra on $n$ generators.
\end{theorem}
\begin{proof}
  By quantifier elimination of $\LH^*$ and~\zcref{lem:literal-normal-form}, each formula of $\LH^*$ in the context $\ov x$ of length $n$ is equivalent to one of the form 
  \[ \bigvee_{i\le m} t_i(\ov x) = 1 \wedge s_i(\ov x) \neq 1, \]
  for some families of terms $t_i,s_i$. Recall that free Heyting algebras are local. Thus, they all embeds into some existentially closed local Heyting algebras, and thus equalities between Heyting terms provable in $\LH^*$ are the same as equalities in the free Heyting algebras. Recall the basic open sets $\rg{x}$ of Esakia space as mentioned in~\zcref{subsec:duality}; the above formula then corresponds to the following clopen subset in $\spec H[n]$,
  \[ \bigcup_{i\le m}\rg{t_i} \cap \ov{\rg{s_i}}, \]
  the collection of which forms a clopen basis of $\spec H[n]$. Hence by Stone duality, $S_n(\T)$ coincides with $\spec H[n]$.
\end{proof}

\begin{corollary}\label{cor:open-esakia-map}
  Assuming the model completion $\LH^*$ exists, the canonical projection maps between finitely generated free Esakia spaces are open,
  \[ \spec H[n\plo] \surj \spec H[n], \quad \fa n\omega \]
\end{corollary}
\begin{proof}
  This follows from~\zcref{thm:type-space-are-esakia} and the fact that the canonical projection maps between type spaces of a first-order theory are always open (cf.~\citet[Prop.~4.1]{haykazyan_spaces_2019}), which essentially follows from the fact that we have existential quantifier in the first-order language.
\end{proof}

\begin{remark}
  By~\citet{VGOOL201869}, this implies that IPC has uniform interpolation. We believe the proof here by realising the Esakia spaces $\spec H[n]$ as type spaces for the model completion $\LH^*$ displays a stronger connection between uniform interpolation and the theory of \emph{local} Heyting algebras.
\end{remark}

\section{The topological Galois theory of local Heyting algebras}\label{sec:G}

The topos $\mc K \simeq \Cont(\mc M)$ of topological semi-Galois type naturally admits a surjection from the topos $\Cont(\mc G)$, where $\mc G\subseteq\mc M$ is the topological group of units of $\mc M$, viz.\ the automorphism group of $\mc H$ under pointwise convergence topology,
\[ \Cont(\mc G) \surj \Cont(\mc M) \simeq \mc K. \]
The inverse image of this surjection simply takes a continuous $\mc M$-set to the continuous $\mc G$-set by forgetting about the action of non-invertible elements. The main goal of this section is to obtain an atomic site presentation of $\Cont(\mc G)$, and use it to deduce a form of topological Galois theory for extensions of finite local Heyting algebras.

\subsection{An atomic site presentation}

Recall from~\zcref{subsec:K-as-classifying} that the topos $\mc K \simeq \Cont(\mc M)$ has a site presentation by the principal site $(\Kpp,J)$. In this subsection we show that there is a related atomic site presentation for the topos $\Cont(\mc G)$.

Let $\Kpps$ denote the wide subcategory of $\Kpp$ with rooted Kripke frames and surjective p-morphisms between them. By the amalgamation property of finite local Heyting algebras, $\Kpps$ satisfies the so-called right Ore condition, hence admits an \emph{atomic topology} $J\at$ (cf.~\citet[A2.1.11(h)]{johnstone2002sketches}) generated by any single morphism.

\begin{theorem}\label{thm:site-for-cont-G}
  The atomic topos $\Cont(\mc G)$ is presented by the atomic site $(\Kpps,J\at)$,
  \[ \Cont(\mc G) \simeq \sh(\Kpps,J\at). \]
  A sheaf $X\in\sh(\Kpps,J\at)$ corresponds to the following continuous $\mc G$-set with the canonically induced $\mc G$-action,
  \[ \ct_{P\in\Kpps,x\in X(P)}\HA_{\inj}(\mc UP,\mc H), \]
  where $\HA_{\inj}$ is the category of Heyting algebras with embeddings between them.
\end{theorem}
\begin{proof}
  Similar to the proof of~\zcref{thm:K-topos-is-monoidal}, $\Kpps$ satisfies the amalgamation property and joint embedding property as in~\citet[Def.~3.3]{CARAMELLO2016646}. As we have seen that $\mc H$ is universal and ultrahomogeneous for finite local Heyting algebras, the equivalence follows from Thm.~3.5 of \emph{ibid}.

  Under the duality between finite rooted Kripke frames and finite local Heyting algebras, the category $\Kpps$ restricts to a duality with finite local Heyting algebras and embeddings between them,
  \[ \mc U \colon \Kpps\op \simeq \HA\fni\loc : \spec. \]
  Hence, their ind-completion is given by locally finite Heyting algebras with embeddings,
  \[ \Ind(\Kpps\op) \simeq \Ind(\HA\loc\fni) \simeq \HA\lfi. \]
  By the characterisation in Thm.~3.5 of \emph{ibid.}, the representable $P\in\Kpps$ is identified as the continuous $\mc G$-set with the canonically induced $\mc G$-action,
  \[ \Ind(\Kpps\op)(\mc UP,\mc H) \cong \HA\lfi(\mc UP,\mc H) = \HA_{\inj}(\mc UP,\mc H). \]
  The general case for arbitrary sheaves follows from left Kan extension.
\end{proof}

\begin{remark}[A localic surjection]\label{rem:localic-surjection}
  The surjection $\Cont(\mc G) \surj \Cont(\mc M)$ is induced by the canonical faithful inclusion $(\Kpps,J\at) \inj (\Kpp,J)$ as a \emph{comorphism of site} in the sense of~\citet{caramello2019denseness}. As this inclusion is in particular faithful, by Prop.~7.11 of \emph{ibid.}\ the surjection $\Cont(\mc G) \surj \Cont(\mc M)$ is in fact \emph{localic}. Hence, the connected atomic topos $\Cont(\mc G)$ classifies some \emph{relational extension} of the geometric theory $\mbb K$ classified by $\mc K$ (cf.~\citet[Thm.~2.3.2]{rogers_topological_2024}), which we will describe in~\zcref{cor:contG-is-double-negation}.
\end{remark}

\subsection{A topological Galois theory for finite local Heyting algebras}\label{subsec:top-galois}

By the proof of~\zcref{thm:site-for-cont-G}, the category $\HA\loc\fni$ dually embeds into the category $\Cont(\mc G)$ of continuous $\mc G$-sets, as \emph{atomic objects}. From the side of the topological Galois theory, the full subcategory of all atomic objects in $\Cont(\mc G)$ are exactly the \emph{continuous transitive $\mc G$-sets} $\Trans(\mc G)$. Hence, we get an embedding 
\[ \mc E \colon \HA\loc\fni \hook \Trans(\mc G)\op, \]
sending each finite local Heyting algebra $A$ to the $\mc G$-set of embeddings into $\mc H$,
\[ \mc E(A) \cong \HA_\inj(A,\mc H). \]
Furthermore, each atomic objects is a \emph{quotient} of representable objects. Hence, this embedding is essentially surjective up to quotients. However, it is not itself essentially surjective, for a reason similar to the fact that $\IKp$ is not exact (cf.~\citet[Rem.~7.5]{YE_2026}). 

\begin{lemma}\label{lem:not-exact}
  There exists a continuous transitive $\mc G$-set that does not come from a finite local Heyting algebra.
\end{lemma}
\begin{proof}
  By~\citet[Thm.~4.16 \& Rem.~4.17(b)]{CARAMELLO2016646}, the embedding $\HA\loc\fni \hook \Trans(\mc G)\op$ is an equivalence if and only if the Yoneda embedding $\Kpps \hook \Cont(\mc G)$ preserves coequalisers. However, a slight modification of the argument in~\citet[Rem.~7.5]{YE_2026} shows this is not the case.
\end{proof}

Notice that any continuous transitive $\mc G$-set $X$ is isomorphic to one of the form $\mc G/N$ for some open subgroup $N$ of $\mc G$, determined up to conjugacy. For a finite local Heyting algebra $A$, we may assume $A \subseteq \mc H$ as a subalgebra; in this case, the open normal subgroup $N_A$ where $\mc E(A) \cong \mc G/N_A$ can be naturally chosen as the set of automorphisms \emph{fixing $A$},
\[ N_A = \scomp{f\in\mc G}{\fa aA fa = a}. \]
We then introduce the following notion:

\begin{definition}[Concrete open subgroup]\label{def:concrete}
  An open subgroup $N$ of $\mc G$ is \emph{concrete}, if the continuous $\mc G$-set $\mc G/N$ is isomorphic to $\mc E(A)$ for some finite local Heyting algebra $A$; equivalently, by $\mc H$ being universal, they are the collection of open subgroups $N_A$ fixing $A$, for some finite subalgebra $A \subseteq \mc H$.
\end{definition}

\begin{theorem}[Topological Galois theory for extensions of finite local Heyting algebras]\label{thm:galois-for-finite-local-Heyting-algebra}
  Let $A \subseteq \mc H$ be a finite subalgebra. Then there is a dual isomorphism below,
  \[ \set{\text{finite local extensions of $A$ in $\mc H$}}\op \cong \set{\text{concrete open subgroups contained in $N_A$}}, \]
  where an open subgroup corresponds to the finite local Heyting algebra of its fixed-points.
\end{theorem}
\begin{proof}
  This is a direct consequence of the fact that $\mc E \colon \HA\fni\loc \hook \Trans(\mc G)\op$ is fully faithful, and transitive $\mc G$-sets are quotients of $\mc G$ by open subgroups; concreteness ensures the resulting transitive $\mc G$-set comes from some intermediate finite local extension.
\end{proof}

A natural question then is to characterise the open subgroups of $\mc G$ of the form $N_A$. By definition, concrete open subgroups are closed under conjugacy. It turns out that this collection is already determined by two conjugacy classes. Recall the orbit $\mc D$ of non-trivial dense elements in $\mc H$ defined in~\zcref{subsec:failure-of-compact}, and $\mc R$ of non-trivial closed elements in $\mc H$ defined in~\zcref{subsec:enough-branching}. We have seen in the proof of~\zcref{prop:not-compact} that $\mc D$ is transitive, and generated by the three element chain,
\[ \mc D \cong \mc E(\set{0 < x < 1}). \]
A similar description applies to $\mc R$ as well, since every closed element $a\in\mc R$ generates the five element subalgebra $\set{0,a,\neg a,a\vee\neg a,1}$,
\[ \mc R \cong \mc E(\set{0,x,\neg x,x\vee\neg x,1}). \]
Hence, $\mc D$ and $\mc R$ determines two conjugacy classes of open subgroups of $\mc G$,
\[ C_{\mc D} \coloneq \scomp{N_d}{d\in\mc D}, \quad C_{\mc R} \coloneq \scomp{N_r}{r\in\mc R}, \]
where $N_d,N_r$ are the open subgroups of $\mc G$ fixing $d,r$, or equivalently the subalgebra generated by them, respectively.

\begin{proposition}\label{prop:concrete-orbit}
  An open subgroup of $\mc G$ is concrete if and only if it is a finite intersection of open subgroups in $C_{\mc D}$ and $C_{\mc R}$.
\end{proposition}
\begin{proof}
  Suppose $0 < a < 1\in\mc H$. Consider the following two elements,
  \[ d_a \coloneq a \vee \neg a, \quad r_a \coloneq \dneg a. \]
  By construction $d_a < 1$ and is dense, hence $d_a \in\mc D$. Also $r_a$ is closed, and $r_a\in\mc R$ if and only if $a$ itself is not dense. Furthermore, it is easy to see that 
  \[ a = d_a \wedge r_a. \]
  This way, it follows that 
  \[ N_a = N_{d_a} \cap N_{r_a}. \]
  On one hand, if $f\in\mc G$ fixes $a$, then it also fixes $d_a$ and $r_a$ because they belong to the subalgebra generated by $a$; on the other hand, if $f$ fixes $d_a,r_a$ then it also fixes their conjunction. Hence, for any finite subalgebra $A \subseteq \mc H$,
  \[ N_A = \bigcap_{a\in A}N_a = \bigcap_{a\in A}N_{d_a} \cap N_{r_a}, \]
  By construction $N_{d_a}\in C_{\mc D}$, and $N_{r_a}\in C_{\mc R}$ or $N_{r_a} = \mc G$. Hence, this completes the proof.
\end{proof}

\section{The Galois topos as a classifying topos}

By construction, $\Cont(\mc G)$ is a connected atomic topos (cf.~\citet[C3.5]{johnstone2002sketches}), and is in particular Boolean. The main goal of this section is to study the relation between the topos $\Cont(\mc G)$ and the model completion $\LH^*$ of the theory of local Heyting algebras. We will show that $\Cont(\mc G)$ is a subtopos of the classifying topos $\Set[\LH^*]$ of existentially closed local Heyting algebras, and in fact coincides with the double negation sheaves $\Cont(\mc G) \simeq \Set[\LH^*]_{\dneg}$ (\zcref{thm:double-negation-atomic}). This naturally leads to a deep connection between the first-order theory $\LH^*$ and the geometric theory $\mbb K$ studied before. 

\subsection{First-order theories with atomic Booleanisation}\label{subsec:Booleanisation}

Let us first observe some general facts about classical first-order theories.

\begin{proposition}\label{prop:booleanisation-atomic}
  Let $\T$ be a single sorted first-order theory and let $\Set[\T]$ be its classifying topos. The following are equivalent:
  \begin{enumerate}
    \item The Booleanisation $\Set[\T]_{\dneg}$ is atomic;
    \item The isolated types in $S_n(\T)$ for any $n$ are dense;
  \end{enumerate}
\end{proposition}
\begin{proof}
  By~\citet[Thm.~2.7(iii)]{caramello_syntactic_2012}, $\Set[\T]_{\dneg}$ is Boolean if and only if it has a separating family of atoms, where an object is an atom if there are exactly two subobjects of it, empty and identity. By construction, for any context $\ov x$ of length $n$, we treat $\ov x$ as an object in the underlying syntactic site of $\T$ and we have
  \[ \sub_{\Set[\T]}(\yon_{\ov x}) \cong \mc O(S_n(\T)), \]
  where on the right we have the lattice of open subsets of $S_n(\T)$. Hence, after sheafification, 
  \[ \sub_{\Set[\T]_{\dneg}}(\ell_{\ov x}) \cong \mc O_r(S_n(\T)), \]
  where $\ell_{\ov x}$ is the sheafified representable, and on the right is the lattice of regular opens in $S_n(\T)$. Since the family $\ell_{\ov x}$ for any finite context $\ov x$ is separating, $\Set[\T]_{\dneg}$ is atomic if and only if the regular opens in $S_n(\T)$ form an atomic Boolean algebra. The atoms in this complete Boolean algebra are precisely the isolated singleton sets, thus it is atomic if and only if the isolated points are dense.
\end{proof}

\begin{remark}[For multi-sorted theories]
  It is straightforward to generalise~\zcref{prop:booleanisation-atomic} to multi sorted theories, where we replace (2) by saying the isolated types are dense in any type space $S_{\ms A_1,\cdots,\ms A_n}(\T)$ for any finite lists of sorts in $\T$.
\end{remark}

\begin{proposition}\label{prop:double-negation-topological-group}
  If $\T$ is furthermore complete, the following are equivalent:
  \begin{enumerate}
    \item The Booleanisation $\Set[\T]_{\dneg}$ is of the form $\Cont(G)$ for a topological group $G$;
    \item It has an atomic model $M$, such that for any finite tuples $\ov a,\ov b$ in $M$, if they realise the same type then there exists an automorphism $g$ of $M$ sending $\ov a$ to $\ov b$. 
  \end{enumerate}
  In this case, the topological group $G$ in (1) can be chosen as the automorphism group of $M$ in (2) with pointwise convergence.
\end{proposition}
\begin{remark}[The case for a countable language]\label{rem:prime-suffices}
  We note that the additional condition for the atomic model in (2) above is automatically satisfied if $\T$ has a countable signature, in which case the atomic model is the same as a prime model, and the condition can be easily shown by a back-and-forth argument.
\end{remark}
\begin{proof}
  (1) $\nt$ (2): By composing with the unique point of $\Cont(G)$
  \[ 
  \begin{tikzcd}
    \Set \ar[r, two heads] & \Cont(G) \simeq \Set[\T]_{\dneg} \ar[r, hook] & \Set[\T]
  \end{tikzcd}
  \]
  we claim we get a model $M$ of $\T$ that is atomic. For any context $\ov x$ of length $n$, and for any isolated point $p\in S_n(\T)$, choose a formula $\varphi_p(\ov x)$ isolating it. By~\zcref{prop:booleanisation-atomic}, isolated types are dense in $S_n(\T)$, and hence after sheafification with double negation, the family of monos $\set{\yon_{\varphi_p(\ov x)}\hook\yon_{\ov x}}_{p \text{ isolating}}$ is jointly epimorphic. By construction, it follows that 
  \[ M^n = \bigcup_{p \text{ isolating}} \scomp{\ov a\in M^n}{\varphi_p(\ov a)}, \]
  which exactly means any tuple $\ov a\in M$ realise some isolated type presented by $\varphi_p(\ov x)$. The fact that $M$ satisfies the additional condition in (2) is that for any $\varphi_p(\ov x)$ for an isolated type $p$, it becomes an atom after sheafification in $\Set[\T]_{\dneg} \simeq \Cont(G)$, which is \emph{transitive}. 

  (2) $\nt$ (1): We first recall from~\citet[Prop.~4.2.11]{caramello2018theories} that $\Set[\T]_{\dneg}$ corresponds to the quotient of $\T$ by adding all geometric formulas that is stably consistent as axioms. A geometric formula in context $\ov x$ of length $n$ can be identified as an open subset in $S_n(\T)$, which is dense. Since the set of isolated points is the smallest dense open subset in $S_n(\T)$, this simply means it should contain all isolated points. Hence, it follows that $M$ must be a point of $\Set[\T]_{\dneg}$, since it only realise isolated points, and thus it satisfies all stably consistent geometric formulas. This way, by~\citet[Thm.~3.1]{CARAMELLO2016646}, the additional homogeneous condition on $M$ implies that $\Set[\T]_{\dneg} \simeq \Cont(G)$ with $G$ the topological automorphism group of $M$.
\end{proof}

\begin{corollary}\label{cor:contG-is-double-negation}
  We have an equivalence
  \[ \Set[\LH^*]_{\dneg} \simeq \Cont(\mc G). \]
  In particular, $\Cont(\mc G)$ classifies the geometric theory of $\mc H$ in the \emph{classical} first-order language of Heyting algebras.
\end{corollary}
\begin{proof}
  This follows from~\zcref{prop:double-negation-topological-group},~\zcref{rem:prime-suffices}, and~\zcref{cor:H-is-the-prime-existentially-closed-model}.
\end{proof}

This way, $\Cont(\mc G)$ classifies a \emph{quotient theory} of the model completion $\LH^*$, in the full first-order language of Heyting algebras. Hence, its points form a subclass of existentially closed local Heyting algebra. We also have a localic surjection $\Cont(G) \surj \Cont(M) \simeq \mc K$ by~\zcref{rem:localic-surjection}, and we have seen in~\zcref{subsec:K-as-classifying} that $\mc K$ classifies certain locally finite local Heyting algebras. Hence, points of $\Cont(G)$ must also be locally finite. In fact, we have a much stronger result:

\begin{theorem}\label{thm:double-negation-atomic}
  We have a pullback diagram of topoi, where here $\LH_c$ denotes the \emph{coherent} theory of local Heyting algebras,
  \[\begin{tikzcd}
    {\Cont(\mc G) \simeq \Set[\LH^*]_{\dneg}} & {\Set[\LH^*]} \\
    {\Cont(\mc M) \simeq \mc K} & {\Set[\LH_c]}
    \arrow[hook, from=1-1, to=1-2]
    \arrow[two heads, from=1-1, to=2-1]
    \arrow["\lrcorner"{anchor=center, pos=0.125}, draw=none, from=1-1, to=2-2]
    \arrow[two heads, from=1-2, to=2-2]
    \arrow[hook, from=2-1, to=2-2]
  \end{tikzcd}\]
  In particular, the category of points of $\Cont(\mc G)$ is the category of locally finite existentially closed local Heyting algebras with embeddings between them.
\end{theorem}
\begin{proof}
  By construction, this pullback classifies, in the first-order language of Heyting algebras, the quotient theory of $\LH^*$ with axioms in $\mbb K$ added (cf.~\zcref{subsec:K-as-classifying}). The theory $\LH^*$ already implies the axioms of local Heyting algebras \eqref{eq:axiom-locality}, and also the algebraically closed part \eqref{eq:axiom-algebraically-closed} essentially by the proof of~\zcref{thm:LH-has-model-completion}. Hence, the remaining axioms to add are \eqref{eq:axiom-locally-finite}, which contributes to local finiteness. This already implies that the pullback is the theory of locally finite existentially closed local Heyting algebras. Furthermore, as a quotient theory of $\LH^*$, the category of points of the pullback sits fully faithfully inside. The morphisms in the category of points of $\Set[\LH^*]$ are exactly embeddings between existentially closed local Heyting algebras, because they are already elementary embeddings by being existentially closed.

  We claim that over the first-order language of $\LH^*$, the family of geometric axioms in \eqref{eq:axiom-locally-finite} can be presented in a slightly different way. For any finite tuple $\ov a$ in $\mc H$ and $A$ the generated finite subalgebra, let $\delta_{\ov a}(\ov x)$ be the first-order formula recording all the equalities and inequalities of the operation table of $A$. We claim that the family of geometric axioms in \eqref{eq:axiom-locally-finite} over $\LH^*$ can equivalently be presented as 
  \begin{equation}\label{eq:completion-axiom-locally-finite}
    \top \vdash \bigvee_{\ov a \in \mc H} \delta_{\ov a}(\ov x).
  \end{equation}
  Indeed, for any formula $\varphi(\ov x) \in \Phi_n$, the finite Heyting algebra $H[n]/\varphi$ it corresponds to only has finitely many different (local) quotients; since $\mc H$ is universal, we can then find corresponding finite families of tuples $\set{\ov a_i}_{i\le n}$ such that $\LH^*$ proves 
  \[ \varphi(\ov x) \vdash \bigvee_{i\le n}\delta_{\ov a_i}(\ov x). \]
  On the other hand, given any $\delta_{\ov a}(\ov x)$, let $A$ be the finite Heyting algebra generated by $\ov a$ in $\mc H$ and $\varphi(\ov x)$ the defining formula with $A \cong H[n]/\varphi$. This way, it follows that $\LH^*$ proves
  \[ \delta_{\ov a}(\ov x) \vdash \varphi(\ov x). \]
  Combining the above, \eqref{eq:axiom-locally-finite} can be equivalently replaced by \eqref{eq:completion-axiom-locally-finite} over $\LH^*$.

  Now notice that $\delta_{\ov a}(\ov x)$ defines the complete type of $\ov a$ in $\mc H$, which is isolated. It follows that by adding \eqref{eq:completion-axiom-locally-finite}, the quotient geometric theory is classified by an \emph{atomic topos}, and by construction $\mc H$ is a \emph{conservative} point of it. By~\citet[Thm.~3.1]{CARAMELLO2016646}, this implies that this topos must be equivalent to $\Cont(\mc G)$.
\end{proof}

\section{Existentially closed locally finite local Heyting algebras}\label{sec:closed}

Since the points of $\Cont(\mc G)$ are locally finite existentially closed local Heyting algebras, the main goal of this section is to provide an alternative characterisation given the site presentation $\Cont(\mc G) \simeq \sh(\Kpps,J\at)$ as seen in~\zcref{thm:site-for-cont-G}. From this, we first see that for a locally finite local Heyting algebra, being existentially closed can be characterised by being $J\at$-continuous for the atomic topology:

\begin{proposition}
  A locally finite Heyting algebra $H$ is existentially closed if and only if the representable functor
  \[ \mc E(H) \coloneq \HA_{\inj}(\mc U-,H) \colon \Kpps\op \to \Set \]
  is $J\at$-continuous for the atomic topology $J\at$.
\end{proposition}
\begin{proof}
  By Diaconescu's theorem (cf.~\citet[B3.2]{johnstone2002sketches}), a point of $\sh(\Kpps,J\at)$ is equivalently a flat $J\at$-continuous functor on $\Kpps\op$. Flat functors are simply filtered colimits of representables (cf.~\citet[Prop.~6.3.7]{borceux1994handbook}), hence are computed by the ind-completion,
  \[ \mb{Flat}(\Kpps\op,\Set) \simeq \Ind(\Kpps\op) \simeq \HA\loc\lfi. \]
  Hence, a flat functor is equivalently a local locally finite Heyting algebra $H$, with the associated presheaf exactly given by the representable $\mc E(H)$ defined above. Then the remaining condition of being a point is exactly $J\at$-continuity.
\end{proof}

This way, we can obtain alternative axiomatisation of existentially closed local Heyting algebras among locally finite ones, by inspecting the requirement of being continuous for the atomic topology $J\at$. For this task, let us introduce a finer analysis of surjective p-morphisms between finite rooted Kripke frames. The following notions of reductions are (slightly modifications of the ones) introduced in~\citet[Sec.~3.1]{bezhanishvili2006lattices}:

\begin{definition}[$\alpha$- and $\beta$-reductions]\label{def:reduction}
  For a poset $P$, a pair of points $x,y\in P$ is said to be 
  \begin{itemize}
    \item $\alpha$-reducible, if $\dv y = \set{y} \cup \dv x$ and $\cv x = \set x \cup \cv y$;
    \item $\beta$-reducible, if $\dv x \backslash \set{x} = \dv y \backslash \set y$.
  \end{itemize}
  A map is called an \emph{$\alpha$-reduction (resp.\ $\beta$-reduction)} if it is obtained by identifying the two $\alpha$-reducible (resp.\ $\beta$-reducible) points in $P$.
\end{definition}

In other words, $x,y$ are $\alpha$-reducible if $x$ is the unique immediate successor of $y$ and $y$ is the unique immediate predecessor of $x$; $x,y$ are $\beta$-reducible if they have the same strict successors.

\begin{remark}[Slight modification of $\alpha$-reducibility]\label{rem:slight-modification-of-alpha}
  In the terminology of~\citet{bezhanishvili2006lattices}, $x,y$ are $\alpha$-reducible as long as the the weaker condition of $x$ being the unique immediate successor of $y$ holds. However, if this holds for $x$ with another point $y'$, then by definition the pair $y,y'$ are $\beta$-reducible; hence an $\alpha$-reduction in the sense of~\citet{bezhanishvili2006lattices}, on the class of finite posets, can always be obtained by a finite sequence of $\beta$-reduction followed by an $\alpha$-reduction in the sense of~\zcref{def:reduction}. 
\end{remark}

\begin{lemma}\label{prop:reduction-decomposition}
  A surjective p-morphism between two finite poset can always be written as a finite composition of $\alpha$- and $\beta$-reductions.
\end{lemma}
\begin{proof}
  This follows from~\citet[Lem.~3.1.7]{bezhanishvili2006lattices} and~\zcref{rem:slight-modification-of-alpha}.
\end{proof}

Hence, we may define two coarser topologies $J_\alpha,J_\beta$ on $\Kpps$, generated by $\alpha$- and $\beta$-reductions, respectively. \zcref{prop:reduction-decomposition} then implies that the atomic topology $J\at$ is generated by these two topologies,
\[ J\at = J_\alpha \vee J_\beta. \]
Since these reduction maps only identify one point at a time, it is much easier to describe their corresponding axiomatisation on the class of locally finite local Heyting algebras. It turns out that the two axiomatisations induced by $J_\alpha$ and $J_\beta$ are closely connected to the \emph{density} and \emph{splitting} axioms of existentially closed Heyting algebras in~\citet{darniere2018model}. In fact, this connection is already implicit and in algebraic form in the development of minimal extensions of finite co-Heyting algebras in~\citet{darniere_model-completion_2010}.

\subsection{$\alpha$-reduction and density}

Following~\citet{darniere2018model}, we introduce the following relative density relation on Heyting algebras:

\begin{definition}[Relative density]
  For any Heyting algebra $H$ and $a,b\in H$, we say \emph{$b$ is relatively dense over $a$}, denoted as $a \ll b$, if $a \le b$ and $b \to a = a$. Equivalently, this says $b$ is dense in the Heyting algebra $\dv a$.
\end{definition}

\begin{remark}
  By construction, $\ll$ is a strict order on $H\backslash\set1$, while $a \ll 1$ for any $a\in H$. Furthermore, as $\ll$ is defined by Heyting equations, it is preserved by Heyting homomorphisms and reflected by embeddings of Heyting algebras.
\end{remark}

The density axiom introduced in \emph{loc.\ cit.}\ says the relation $\ll$ on $H\backslash\set 1$ is a dense order without any maximal points:

\begin{definition}[Density]
  A Heyting algebra $H$ satisfies the \emph{density axiom}, if for any $a\neq 1\in H$ and for any $a \ll c$, there exists $b\neq 1$ that $a \ll b \ll c$.
\end{definition}

Our goal is to show that the axiomatisation induced by $J_\alpha$ is exactly the density axiom. For this we first observe the following simple lemma:

\begin{lemma}\label{lem:finite-ll}
  Let $P$ be a finite (rooted) Kripke frame, and let $U\subseteq V \in \mc UP$. Then $U\ll V$ in $\mc UP$ if and only if every point outside $U$ has a successor in $V\backslash U$.
\end{lemma}
\begin{proof}
  The implication $V \to U$ in $\mc UP$ is computed as below,
  \[ V \to U = \scomp{x\in P}{\forall x\le y.\, y \in V \to y \in U}. \]
  Then $V \to U = U$ if for any $x\not\in U$, there exists some $x \le y$ that $y\in V\backslash U$.
\end{proof}

\begin{proposition}\label{prop:density}
  For any locally finite local Heyting algebra, its representable embedding $\mc E(H)$ on $\Kpps$ is $J_\alpha$-continuous if and only if $H$ satisfies the density axiom.
\end{proposition}
\begin{proof}
  For the only if direction, suppose $H$ is a locally finite local Heyting algebra satisfying the density axiom. Let $P$ be a finite rooted Kripke frame, with two points $x_0<x_1$ that are $\alpha$-reducible in the sense of~\zcref{def:reduction}. Let $P \surj Q$ be the $\alpha$-reduction identifying $x_0,x_1$ to $x$. Suppose we have identified an embedding $\mc UQ \subseteq H$, we show it can be extended to $\mc UQ\subseteq\mc UP\subseteq H$. Consider the following two upsets $U,V\in\mc UQ$,
  \[ U \coloneq Q\backslash\cv x, \quad V \coloneq U \cup \set{x}. \]
  By~\zcref{lem:finite-ll}, $U\ll V$. By density of $H$, we can find some $a\in H$ that
  \[ U \ll a \ll V. \]
  Let $A$ be the finite subalgebra generated by $\mc UQ \cup \set{a}$, and let $P' \coloneq \spec A$. Let $W$ be the upset of $P'$ corresponding to $a\in A$. This gives us a surjective p-morphism 
  \[ q \colon P' \surj Q, \]
  where $q\inv(U) \ll W \ll q\inv(V)$. Furthermore, by construction, the following two subsets 
  \[ W\backslash q\inv(U), \quad q\inv(V)\backslash W \]
  partition the fibre of $x\in Q$ over $q$. We may then factorise $q$ as 
  \[
  \begin{tikzcd}
    P' \ar[r, two heads, "p"] & P \ar[r, two heads] & Q
  \end{tikzcd}
  \]
  where $p$ sends points in $W\backslash q\inv(U)$ to $x_1$ and $q\inv(V)\backslash W$ to $x_0$. If $p$ is a well-defined p-morphism, we are done, since then the composite $\mc UP \inj \mc UP' = A \subseteq H$ is the desired extension. For any $u\in P'$, suppose $p(u) \le x_0$. Then $u$ lies outside $W$; by $W \ll q\inv(V)$ and~\zcref{lem:finite-ll}, there exists $u\le u'$ such that $u'\in q\inv(V)\backslash W$, and by definition $p(u')=x_0$. Similarly, suppose $p(u) \le x_1$, then $u$ lies outside $q\inv(U)$. Again by $q\inv(U) \ll W$, there exists $u\le u'$ such that $u'\in W\backslash q\inv(U)$, and thus $p(u') = x_1$. The other lifting conditions follow from the fact that the composite $P' \surj Q$ by construction is a p-morphism.

  On the other hand, suppose $\mc E(H)$ is $J_\alpha$-continuous. Suppose we have $a \ll b$ with $a\neq 1$ in $H$. Let $A\subseteq H$ be the finite local Heyting algebra generated by $a,b$, and let $Q \coloneq \spec A$, with $U \ll V$ in $\mc UQ$ corresponding to $a,b$, respectively. Consider the maximal points in $Q$ outside $U$, 
  \[ M \coloneq (Q\backslash U)_{\max}. \]
  Since $U \ll V$, $M \subseteq V$ by~\zcref{lem:finite-ll}. We may then duplicate each $m \in M$ to a pair $m_0 < m_1$ by adding an immediate predecessor. This results in a surjective p-morphism 
  \[ p \colon P \surj Q, \]
  which is simply a finite composite of $\alpha$-reductions. Consider the following upset in $P$,
  \[ W \coloneq p\inv(U) \cup \scomp{m_+}{m\in M}. \]
  By construction, $p\inv(U) \ll W$, because every point outside $U$ reaches some point in $M$, hence points outside in $p\inv(U)$ reaches some $m_+$ for $m\in M$. Furthermore, $W\ll p\inv(V)$, because if $x$ lies outside $W$, then it either reaches some $m_+$ for $m\in M$, which lies in $p\inv(V)$ since $M\subseteq V$; or it reaches some maximal points in $p\inv(U)$, which is contained in $p\inv(V)$. Hence, by $J_\alpha$-continuity, we get an extension 
  \[
  \begin{tikzcd}
    A=\mc UQ \ar[r, tail] \ar[d, tail] & H \\
    \mc UP \ar[ur, tail, dashed]
  \end{tikzcd}
  \]
  where the image of $p\inv(U) \ll W \ll p\inv(V)$ in $H$ exactly gives us $a \ll c \ll b$.
\end{proof}

\subsection{$\beta$-reduction and splitting}

Another axiom introduced in~\citet{darniere2018model} is the \emph{splitting axiom}. In our context of local Heyting algebras, we need a very slight modification of this axiom, which we require $v_0, v_1 \neq 1$ below:

\begin{definition}[Local splitting]\label{def:local-splitting}
  A local Heyting algebra $H$ satisfies the \emph{local splitting axiom} if for any $u,v_0,v_1\in H\backslash\set 1$ with $u \ll v_0 \wedge v_1$, there exists $u_0,u_1\in H\backslash\set{1}$ such that 
  \begin{align*}
    u_0 \to u &= u_1 \le v_1 \\
    u_1 \to u &= u_0 \le v_0 \\
    u_0 \vee u_1 &= v_0 \vee v_1
  \end{align*}
\end{definition}

\begin{lemma}\label{lem:local-meet}
  Let $u_0,u_1$ form a local splitting pair as in~\zcref{def:local-splitting}. Then we have 
  \[ u \le u_0,u_1, \quad u = u_0 \wedge u_1. \]
\end{lemma}
\begin{proof}
  By assumption, $u_i = u_{i-1} \to u \ge u$. Furthermore,
  \[ u_0 \wedge u_1 = u_0 \wedge (u_0 \to u) = u_0 \wedge u = u. \qedhere \]
\end{proof}

\begin{proposition}\label{prop:splitting}
  For a locally finite local Heyting algebra $H$, its representable flat functor $\mc E(H)$ is $J_\beta$-continuous if and only if $H$ satisfies the local splitting axiom.
\end{proposition}
\begin{proof}
  Let $H$ satisfy the local splitting axiom. Consider a $\beta$-reduction $P \surj Q$, where we have identified two points $x_0,x_1\in P$ with the same strict successors to the point $x\in Q$. For $y\neq x\in Q$ we may also write $\hat y$ as the unique preimage of $y$ in $P$. Suppose we have embedded $\mc UQ \subseteq H$ as a subalgebra. We show there is an extension $\mc UQ \subseteq \mc UP \subseteq H$. Let $U$ again be the following upset in $Q$,
  \[ U \coloneq Q\backslash\cv x. \]
  Also consider the following two down sets in $Q$ distinguished by $x_0,x_1$,
  \[ D_i \coloneq \scomp{y<x}{\hat y \le x_i}, \quad i = 0,1. \]
  By construction, $D_0 \cup D_1 = \cv x$. Define the following upsets 
  \[ V_i \coloneq Q\backslash D_{1-i}. \]
  By construction we have $V_0 \cap V_1 = U \cup \set{x}$, which means $U \ll V_0 \cap V_1$. Also since the root is contained $D_0\cap D_1$, $V_0 \cup V_1 \neq Q$. Hence by assumption, there exists a local splitting pair $u_0,u_1$ of $H$. Consider the subalgebra generated by $\mc UQ\cup\set{u_0,u_1}$ in $H$. This induces a dual surjective p-morphism 
  \[ q \colon P' \surj Q, \]
  where $U_0,U_1\in\mc UP'$ are the elements corresponding to $u_0,u_1$. This way, for $i = 0,1$,
  \[ U_i \subseteq q\inv(V_i), \quad U_0 \cup U_1 = q\inv(V_0) \cup q\inv(V_1), \quad U_i \to q\inv(U) = U_{1-i}. \]
  In particular, by a slight modification of the proof of~\zcref{lem:finite-ll}, the implications above means that 
  \[ y \in P'\backslash U_{1-i} \qeff \exists y\le y'.\, y'\in U_i\backslash q\inv(U) = U_i \cap q\inv(\cv x). \]
  Since $U_i$ is upward closed and $q$ is a p-morphism, the above is equivalent to
  \begin{equation}\label{eq:splitting-implication}
    y \in P'\backslash U_{1-i} \qeff \exists y\le y'.\, y'\in U_i \cap q\inv(x).
  \end{equation}
  By~\zcref{lem:local-meet}, $U_0\cap U_1 = q\inv(U) = P'\backslash q\inv(\cv x)$. Furthermore, as $V_0 \cap V_1 = U \cup \set{x}$,
  \[ q\inv(x) \subseteq q\inv(V_0) \cap q\inv(V_1) \subseteq q\inv(V_0)\cup q\inv(V_1) = U_0 \cup U_1. \]
  It follows that $U_0,U_1$ form a partition of $q\inv(x)$. We then define $p \colon P' \surj P$ factoring $q$,
  \[
  \begin{tikzcd}
    P' \ar[r, two heads, "p"] & P \ar[r, two heads] & Q
  \end{tikzcd}
  \]
  by specifying that for any $y\in q\inv(x)$, $p(y) = x_i$ if $y\in U_i$; the other values of $p$ are fixed by $q$ already. As in the proof of~\zcref{prop:density}, it suffices to show $p$ is a p-morphism. Similarly as the proof in~\zcref{prop:density} before, it suffices to check the lifting conditions for $x_0,x_1$, viz.\ the case $py \le x_i$ for $i=0,1$. Suppose we have $py < x_i$. Then by construction $qy \in D_i$, and thus $y \not\in q\inv(V_{1-i})$. This shows $y \not\in U_{1-i}$, and by \eqref{eq:splitting-implication} it follows that there exists $y \le y'$ such that $y' \in U_i \cap q\inv(x)$, viz.\ $py' = x_i$. This shows $p$ is a $p$-morphism.

  On the other hand suppose $\mc E(H)$ is $J_\beta$-continuous. To show $H$ satisfies local splitting, consider $u,v_0,v_1 \in H\backslash\set{1}$ with $u \ll v_0 \wedge v_1$ and $v_0 \vee v_1 \neq 1$. Consider the finite subalgebra generated by $u,v_0,v_1$, and let $Q$ be its spectrum. We may identify the three points as upsets $U,V_0,V_1\in\mc UQ$, respectively. Consider the following poset $P$,
  \[ P \coloneq Q\backslash(V_0 \cup V_1) \coprod V_0 \times \set{0} \coprod V_1 \times \set{1}. \]
  The orders on $P$ are defined as follows: 
  \begin{itemize}
    \item the orders on each individual parts remain the same;
    \item for any $x\in Q\backslash V_0 \cup V_1$ and $(y_i,i)$, $x \le (y_i,i)$ if and only if $x \le y_i$;
    \item points in $V_0 \times \set{0}$ and $V_1 \times \set{1}$ are incomparable. 
  \end{itemize}
  Let $p \colon P \surj Q$ be the evident surjective p-morphism. In fact, it is a finite composite of $\beta$-reductions with the duplicated points lying in $V_0 \cap V_1$: we may start from the maximal points of $V_0 \cap V_1$ in each component and identify them accordingly; recursively after the identification at each rank $n$, the points in $V_0 \cap V_1$ at rank $n+1$ becomes $\beta$-reducible, and we may identify them. This way, 
  \[ p\inv(V_i) = \prth{V_i \times \set{i}} \cup \prth{(V_0 \cap V_1) \times \set{1-i}}, \quad p\inv(U) = (U \times \set{0}) \cup (U \times \set{1}). \]
  We may then define 
  \[ U_i \coloneq p\inv(U) \cup (V_i \times \set{i}) = (V_i \times \set{i}) \cup (U \times \set{1-i}). \]
  By construction $U_i \subseteq p\inv(V_i)$, and $U_0 \cup U_1 = (V_0 \times \set{0}) \cup (V_1 \times \set{1}) = p\inv(V_0) \cup p\inv(V_1)$. To compute $U_i \to p\inv(U)$ we see which points reach $U_i\backslash p\inv(U) = V_i\backslash U \times \set{i}$. Points in $V_{1-i} \times \set{1-i}$ and $U \times \set{i}$ evidently cannot. Points in $V_i\backslash U \times\set{i}$ evidently can. Now for $x\in Q\backslash(V_0 \cup V_1)$, since $U \ll V_0 \cap V_1$, by~\zcref{lem:finite-ll}, it has some successor in $(V_0\cap V_1)\backslash U$, hence it reaches $V_i\backslash U\times\set{i}$. It follows that the points cannot reach $U_i\backslash p\inv(U)$ are 
  \[ (V_{1-i} \times \set{1-i}) \cup (U \times \set{i}) = U_{1-i}. \]
  Hence, $U_i \to p\inv(U) = U_{1-i}$. This way, $\mc UP$ realises a local splitting pair $U_0,U_1$ for $U,V_0,V_1$ under $p\inv$. Since $p$ is a composition of $\beta$-reductions, by $\mc E(H)$ being $J_\beta$-continuous, the embedding $\mc UQ \subseteq H$ has an extension $\mc UQ \subseteq \mc UP \subseteq H$, which provides the local splitting pair of $u,v_0,v_1$ in $H$. Hence, $H$ satisfies the splitting axiom.
\end{proof}

\begin{theorem}\label{thm:alpha-beta-thm}
  A locally finite local Heyting algebra is existentially closed if and only if it satisfies the density and local splitting axioms.
\end{theorem}

\bibliographystyle{plainnat}
\bibliography{mybib}

@article{darniere_model-completion_2010,
	title = {Model-completion of varieties of co-{Heyting} algebras},
	journal = {Houston Journal Of Mathematics},
	author = {Darniere, Luck and Junker, Markus},
	year = {2018},
	volume ={44},
	number = {1},
	pages = {49--82},
}

@phdthesis{bezhanishvili2006lattices,
  title={Lattices of intermediate and cylindric modal logics},
  author={Bezhanishvili, Nick},
  year={2006},
  school={University of Amsterdam}
}

@book{borceux1994handbook,
  title={Handbook of Categorical Algebra: Basic category theory},
  author={Borceux, Francis},
  volume={1},
  year={1994},
  publisher={Cambridge University Press}
}

@article{haykazyan_spaces_2019,
	title = {SPACES OF TYPES IN POSITIVE MODEL THEORY},
	volume = {84},
	issn = {0022-4812, 1943-5886},
	doi = {10.1017/jsl.2018.84},
	language = {en},
	number = {2},
	journal = {The Journal of Symbolic Logic},
	author = {Haykazyan, Levon},
	month = jun,
	year = {2019},
	pages = {833--848},
}

@article{ploscica_monotone-cevian_2025,
	title = {Monotone-{Cevian} and Finitely Separable Lattices},
	volume = {42},
	issn = {1572-9273},
	doi = {10.1007/s11083-024-09678-6},
	number = {1},
	journal = {Order},
	author = {Ploščica, Miroslav and Wehrung, Friedrich},
	year = {2025},
	pages = {211--229},
}

@article{wehrung2019spectral,
  title={Spectral spaces of countable Abelian lattice-ordered groups},
  author={Wehrung, Friedrich},
  journal={Transactions of the American Mathematical Society},
  volume={371},
  number={3},
  pages={2133--2158},
  year={2019}
}

@article{dolinka_bergman_2014,
	title = {The {Bergman} property for endomorphism monoids of some {Fraïssé} limits},
	volume = {26},
	copyright = {De Gruyter expressly reserves the right to use all content for commercial text and data mining within the meaning of Section 44b of the German Copyright Act.},
	issn = {1435-5337},
	doi = {10.1515/form.2011.153},
	language = {en},
	number = {2},
	urldate = {2026-11-28},
	journal = {Forum Mathematicum},
	publisher = {De Gruyter},
	author = {Dolinka, Igor},
	month = mar,
	year = {2014},
	pages = {357--376},
}

@article{irwin2006projective,
  title={Projective {F}ra{\"\i}ss{\'e} limits and the pseudo-arc},
  author={Irwin, Trevor and Solecki, S{\l}awomir},
  journal={Transactions of the American Mathematical Society},
  volume={358},
  number={7},
  pages={3077--3096},
  year={2006}
}

@article{grilletti_esakia_2024,
	title = {Esakia duals of regular {Heyting} algebras},
	volume = {85},
	copyright = {2023 The Author(s)},
	issn = {1420-8911},
	doi = {10.1007/s00012-023-00833-5},
	language = {en},
	number = {1},
	urldate = {2026-11-27},
	journal = {Algebra universalis},
	publisher = {Springer International Publishing},
	author = {Grilletti, Gianluca and Quadrellaro, Davide Emilio},
	month = feb,
	year = {2024},
	pages = {5},
}

@article{wallace1963relative,
  title={Relative ideals in semigroups {II}: The relations of {G}reen},
  author={Wallace, AD},
  journal={Acta Mathematica Hungarica},
  volume={14},
  number={1-2},
  pages={137--148},
  year={1963},
  publisher={Akad{\'e}miai Kiad{\'o}, co-published with Springer Science+ Business Media BV~…}
}

@article{green1951structure,
  title={On the structure of semigroups},
  author={Green, James Alexander},
  journal={Annals of Mathematics},
  volume={54},
  number={1},
  pages={163--172},
  year={1951},
  publisher={JSTOR}
}

@book{johnstone2002sketches,
  title={Sketches of an Elephant: a topos theory compendium},
  author={Johnstone, Peter T.},
  volume={1, 2},
  year={2002},
  publisher={Oxford University Press}
}

@article{caramello_fraisses_2014,
	title = {Fraïssé’s construction from a topos-theoretic perspective},
	volume = {8},
	issn = {1661-8297},
	number = {2},
	journal = {Logica Universalis},
	author = {Caramello, Olivia},
	year = {2014},
	pages = {261--281},
}

@book{Hodges_1993, 
place={Cambridge}, 
series={Encyclopedia of Mathematics and its Applications}, 
title={Model Theory}, 
publisher={Cambridge University Press}, 
author={Hodges, Wilfrid}, 
year={1993}, 
collection={Encyclopedia of Mathematics and its Applications}}

@book{Gehrke_van,
place={Cambridge}, 
series={Cambridge Tracts in Theoretical Computer Science}, 
title={Topological Duality for Distributive Lattices: Theory and Applications}, 
publisher={Cambridge University Press}, 
author={Gehrke, Mai and van Gool, Sam}, 
year={2024}, 
collection={Cambridge Tracts in Theoretical Computer Science}
}

@book{Steinberg2016,
author="Steinberg, Benjamin",
title="Representation Theory of Finite Monoids",
year="2016",
publisher="Springer International Publishing",
address="Cham",
pages="3--16",
isbn="978-3-319-43932-7",
doi="10.1007/978-3-319-43932-7",
}

@article{Kubiś2015,
title = {Injective objects and retracts of {F}raïssé limits},
author = {Wiesław Kubiś},
pages = {807--842},
volume = {27},
number = {2},
journal = {Forum Mathematicum},
doi = {doi:10.1515/forum-2012-0081},
year = {2015},
lastchecked = {2026-11-25}
}

@article{VGOOL201869,
title = {An open mapping theorem for finitely copresented {E}sakia spaces},
journal = {Topology and its Applications},
volume = {240},
pages = {69-77},
year = {2018},
issn = {0166-8641},
doi = {10.1016/j.topol.2018.03.006},
author = {Samuel J. {van Gool} and Luca Reggio},
}

@article{bezhanishvili_profinite_2008,
	title = {Profinite {Heyting} Algebras},
	volume = {25},
	issn = {1572-9273},
	doi = {10.1007/s11083-008-9089-1},
	number = {3},
	journal = {Order},
	author = {Bezhanishvili, Guram and Bezhanishvili, Nick},
	year = {2008},
	pages = {211--227},
}

@article{CARAMELLO2016646,
title = {Topological {G}alois theory},
journal = {Advances in Mathematics},
volume = {291},
pages = {646-695},
year = {2016},
issn = {0001-8708},
doi = {10.1016/j.aim.2015.11.050},
author = {Olivia Caramello},
}

@article{caramello_syntactic_2012,
	title = {SYNTACTIC CHARACTERIZATIONS OF PROPERTIES OF CLASSIFYING TOPOSES},
	volume = {26},
	issn = {1201-561X},
	number = {2},
	journal = {Theory and Applications of Categories},
	author = {Caramello, Olivia},
	year = {2012},
}

@article{rogers_topological_2024,
	title = {Topological endomorphism monoids of models of geometric theories},
	volume = {42},
	number = {3},
	journal = {Theory and Applications of Categories},
	author = {Rogers, Morgan},
	year = {2024},
	pages = {41--58},
}

@book{caramello2018theories,
  title={Theories, Sites, Toposes: Relating and studying mathematical theories through topos-theoretic `bridges'},
  author={Caramello, Olivia},
  year={2018},
  publisher={Oxford University Press},
	place={Oxford}
}

@article{caramello2019denseness,
  title={Denseness conditions, morphisms and equivalences of toposes},
  author={Caramello, Olivia},
  journal={arXiv preprint arXiv:1906.08737},
  year={2019}
}

@article{darniere2018model,
  author = {Darni{\`e}re, Luck},
  title = {On the model-completion of {H}eyting algebras},
  year = {2018},
  journal = {arXiv preprint arXiv 1810.01704},
}

@phdthesis{rogersthesis,
	author = {Rogers, Morgan},
	school = {Università degli Studi dell’Insubria},
	year = {2021},
	title = {Toposes of Monoid Actions},
}

@article{YE_2026, 
title={COEXACT COMPLETION OF PROFINITE {H}EYTING ALGEBRAS AND UNIFORM INTERPOLATION}, 
DOI={10.1017/S1755020326101427}, 
journal={The Review of Symbolic Logic}, 
author={Ye, Lingyuan}, 
year={2026}, 
pages={1–28}}

@book{Ghilardi2002,
author="Ghilardi, Silvio
and Zawadowski, Marek",
title="Sheaves, Games, and Model Completions: A Categorial Approach to Nonclassical Propositional Logics",
year="2002",
publisher="Springer Netherlands",
address="Dordrecht",
isbn="978-94-015-9936-8",
doi="10.1007/978-94-015-9936-8",
}

@article{pitts_interpretation_1992,
	title = {On an Interpretation of Second Order Quantification in First Order Intuitionistic Propositional Logic},
	volume = {57},
	issn = {00224812},
	doi = {10.2307/2275175},
	number = {1},
	journal = {The Journal of Symbolic Logic},
	publisher = {Association for Symbolic Logic, Cambridge University Press},
	author = {Pitts, Andrew M.},
	year = {1992},
	pages = {33--52},
}

\end{document}